\documentclass[11pt,a4paper]{article}
\pdfoutput=1
\usepackage[nosort]{cite}
\usepackage[british]{babel}
\usepackage{amsmath,amssymb,amsthm,amsfonts}
\IfFileExists{bbm.sty}{\usepackage{bbm}}{\newcommand{\mathbbm}{\mathrm}}
\IfFileExists{mathabx.sty}{\usepackage{mathabx}}{}
\IfFileExists{boondox-cal.sty}{\usepackage{boondox-cal}}{}
\usepackage{tikz}
\usetikzlibrary{cd,arrows,patterns,decorations.markings}
\tikzcdset{
	arrow style=math font
}
\usepackage{xcolor}
\usepackage[textwidth = 430 pt, textheight = 630 pt]{geometry}
\definecolor{MyDarkBlue}{rgb}{0.15,0.25,0.45}
\usepackage[linktocpage=true,hypertexnames=false]{hyperref}

\newcommand{\SPTitle}{Higher principal connections as~homotopy~coherent~lifts}

\newcommand{\SPAuthor}{Jiří Nárožný}
\newcommand{\SPAffiliations}{%
	\begingroup\footnotesize
	Czech Technical University in Prague,
	Masaryk Institute of Advanced Studies, Prague, Czech Republic\\[0.4em]
	Metropolitan University Prague,
	Department of International Business, Prague, Czech Republic\\[0.4em]
	Charles University,
	Faculty of Mathematics and Physics, Prague, Czech Republic%
	\endgroup
}
\newcommand{\SPEmail}{jiri.narozny@cvut.cz}
\hypersetup{
	colorlinks=true,
	citecolor=MyDarkBlue,
	linkcolor=MyDarkBlue,
	urlcolor=MyDarkBlue,
	pdftitle={\SPTitle},pdfauthor={\SPAuthor},
	pdfsubject={Flat higher principal connections and the Atiyah section property},
	pdfkeywords={Higher principal bundles, flat higher connections, Atiyah groupoids,
		homotopy coherent lifts, cohesive infinity-topoi, bundle gerbes},
	breaklinks=true
}

\let\fn\footnote
\renewcommand{\footnote}[1]{\linespread{1.1}\fn{#1}\linespread{1.29}}
\makeatletter
\renewcommand{\section}{\@startsection
	{section}{1}{\z@}{-3.5ex plus -1ex minus
		-.2ex}{2.3ex plus .2ex}{\bf\mathversion{bold} }}
\renewcommand{\subsection}{\@startsection{subsection}{2}{\z@}{-3.25ex
		plus -1ex minus
		-.2ex}{1.5ex plus .2ex}{\bf\mathversion{bold} }}
\renewcommand{\subsubsection}{\@startsection{subsubsection}{3}{\z@}{-3.25ex
		plus -1ex minus
		-.2ex}{1.5ex plus .2ex}{\bf\mathversion{bold} }}

\renewcommand{\@seccntformat}[1]{\@nameuse{the#1}.~~}

\@addtoreset{equation}{section}
\renewcommand*\l@section{\@dottedtocline{1}{0em}{2em}}
\renewcommand*\l@subsection{\@dottedtocline{2}{2em}{2.4em}}
\renewcommand*\l@subsubsection{\@dottedtocline{4}{3.8em}{3.7em}}
\renewcommand\tableofcontents{%
	\section*{\large\contentsname
		\@mkboth{%
			\MakeUppercase\contentsname}{\MakeUppercase\contentsname}}%
	{\baselineskip=15pt plus 2pt minus 1pt
		\@starttoc{toc}}%
}

\makeatother

\newtheorem{thm}{Theorem}[section]

\newtheorem{lemma}[thm]{Lemma}
\newtheorem{definition}[thm]{Definition}
\newtheorem{theorem}[thm]{Theorem}
\newtheorem{prop}[thm]{Proposition}
\newtheorem{cor}[thm]{Corollary}
\newtheorem{rem}[thm]{Remark}
\newtheorem{exam}[thm]{Example}

\newcommand{\id}{\mathrm{id}}

\title{\parbox{0.90\textwidth}{\centering\LARGE\bfseries\SPTitle}}
\author{\SPAuthor\\[0.45em]%
	\parbox{0.97\textwidth}{\centering\small
		\SPAffiliations\\[0.18em]
		\href{mailto:\SPEmail}{\texttt{\SPEmail}}%
	}}
\date{}
\begin{document}
	\maketitle

	\begin{abstract}
		We introduce the Atiyah section property for flat higher principal connections
		as a lifting problem over the higher pair groupoid in a cohesive
		\((\infty,1)\)-topos. In the setting of smooth higher stacks \(\mathbf H\),
		let \(g\colon M\to\mathbf B\mathsf G\) classify a principal \(\mathsf G\)-bundle
		over a non-empty finite-dimensional smooth manifold \(M\).
		We prove that truncated homotopy lifts are in bijection with flat connection
		classes over \([g]\) in \(\mathsf{Ho}(\mathbf H)\). We further show that
		the space of coherent lifts is equivalent to the homotopy fibre over \(g\)
		of the map that forgets the connection. A coherent lift thus consists of a
		flat connection together with a chosen identification of its underlying
		bundle with the bundle classified by \(g\). For the trivial \(U(1)\)-bundle
		over \(\mathbb R\), infinitely many pairwise non-homotopic coherent lifts
		lie over the unique truncated homotopy lift.
		For a circle gerbe on \(M\), a choice of flat refinement yields an
		equivalence between the space of coherent lifts and the nerve of the
		groupoid whose objects are closed \(2\)-forms on \(M\) and whose morphisms
		\(B\to B'\) are \(1\)-forms \(a\) satisfying \(B'-B=\mathrm{d}a\).
		We also show that for the trivial gerbe on the oriented sphere \(S^2\), if we choose
		the trivial flat refinement to correspond to the zero \(2\)-form, then the truncation map sends the connected component represented by \(B\) to the class of \(\int_{S^2}B\)
		in \(\mathbb R/\mathbb Z\).
	\end{abstract}

	\begingroup
	\par

	\par
	\endgroup

	\newpage
	\tableofcontents

\section*{Introduction and summary}

Atiyah \cite{Atiyah1957Connections} characterised holomorphic connections on a
complex analytic principal bundle as holomorphic splittings of an exact
sequence of vector bundles. In the smooth setting, connections on a
principal \(G\)-bundle \(P\to M\) are likewise in one-to-one
correspondence with vector bundle splittings of the associated
\textit{Atiyah sequence}. The connection is flat precisely when
the splitting \(TM\to TP/G\) preserves the Lie bracket on underlying bundle sections. In this case,
parallel transport assigns to each homotopy class of paths from \(x\) to
\(y\) a \(G\)-equivariant isomorphism \(P_x\to P_y\). This defines a
morphism from the fundamental groupoid of \(M\) to the Atiyah groupoid
of \(P\) over the pair groupoid of \(M\). This work asks one central question -- how can this picture be formulated in higher differential geometry?

Let \(M\) be a non-empty smooth finite-dimensional manifold, regarded as
an object of the cohesive \((\infty,1)\)-topos \(\mathbf{H}\) of smooth
higher stacks, and let \(g\colon M\to\mathbf{B}\mathsf{G}\) classify a
higher principal bundle. Under the cohesive adjunction
\(\mathbf{\Pi}\dashv\flat\), a flat connection is represented by a
morphism \(\nabla\colon\mathbf{\Pi}(M)\to\mathbf{B}\mathsf{G}\).
Its restriction along the shape unit \(i_M\colon M\to\mathbf{\Pi}(M)\)
classifies the underlying bundle. Thus the class of \(\nabla\) lies over
\([g]\) precisely when \([\nabla\circ i_M]=[g]\) in
\(\mathsf{Ho}(\mathbf{H})\).

To describe desired data and its properties in more conceptual way, we choose an effective
epimorphism--monomorphism factorisation
\[
M \xrightarrow{\,g'\,} \mathsf{coim}_1(g)
\xrightarrow{\,c_g\,} \mathbf{B}\mathsf{G}.
\]
The \v{C}ech nerves of \(i_M\), \(g'\) and \(M\to *\) give,
respectively, the higher fundamental, Atiyah and pair groupoids.
In this document we show that flat connection classes over \([g]\) are in bijection with
lifts in the truncated Atiyah triangle whose component on \(M\) is the
identity (Theorem \ref{maint}).

We then form the lifting problem in the slice \((\infty,1)\)-category of
groupoid objects over the higher pair groupoid. Since the effective
epimorphism \(i_M\) is left orthogonal to the monomorphism \(c_g\), the
resulting space of coherent lifts admits an equivalence (Theorem \ref{coherent-flat-comparison})
\[
\mathcal{L}_g \simeq
\mathsf{hofib}_{g}\!\left(
\mathsf{Map}_{\mathbf{H}}\bigl(\mathbf{\Pi}(M),\mathbf{B}\mathsf{G}\bigr)
\xrightarrow{\,i_M^*\,}
\mathsf{Map}_{\mathbf{H}}\bigl(M,\mathbf{B}\mathsf{G}\bigr)
\right).
\]
A point of this homotopy fibre retains a specified identification
\(\varepsilon\colon\nabla\circ i_M\simeq g\). For the trivial
\(U(1)\)-bundle over \(\mathbb{R}\), there is just one truncated homotopy lift.
The connected components of \(\mathcal{L}_g\), however, are indexed by
\(C^\infty(\mathbb{R},U(1))/U(1)\), the quotient of the smooth gauge
transformations by the constant ones.

We conclude by computing the coherent lift space of a circle gerbe on a
paracompact smooth manifold \(M\). After choosing a flat refinement as
origin, we identify this space with the nerve of the groupoid of closed
\(2\)-forms on \(M\), in which a \(1\)-form \(a\) defines an arrow from
\(B\) to \(B+\mathrm{d}a\)
(Proposition~\ref{circle-gerbe-coherent-lifts}). Thus the connected
components are parametrised by \(H^2_{\mathrm{dR}}(M)\), and the
automorphisms of each object are the closed \(1\)-forms on \(M\).
For the trivial gerbe on the oriented \(2\)-sphere, with its trivial flat
refinement as origin, truncation sends the real period
\(t=\int_{S^2}B\) to its class modulo \(\mathbb Z\). In multiplicative
notation, this class is the surface holonomy \(e^{2\pi i t}\).

The opening part of this article draws extensively on the first chapter
of the author's doctoral dissertation and reproduces substantial portions
of its text. The final
chapter on higher coherent lifts builds on those results and extends
the set-level correspondence of the dissertation to an $\infty$-equivalence of spaces. The present paper also draws inspiration from the author's earlier
work~\cite{Narozny2022Atiyah}. Nevertheless, in this document we develop the theory from first principles, independently of the results established there.

\label{introtohigher}

\section{Preliminaries, terminology, notation}
\subsection{Higher principal bundles}

The following part swiftly establishes the concept of higher principal $\mathsf{G}$-bundle in the context of higher topoi. This notion is defined and discussed in substantially greater extent in \cite{NikolausSchreiberStevenson2015}, \cite{NSS2}.
\begin{definition}
	Let $\mathbf H$ be an $\infty$-topos and $\mathsf{G} \in\mathsf{Grp}(\mathbf H)$ a group object internal to $\mathbf H$, with a delooping object $\mathbf{B}\mathsf{G}$. A $\mathsf{G}$-principal $\infty$-bundle over $M\in\mathbf H$ is an object $P\in \mathbf{H}$ with $\mathsf{G}$-action whose colimit (geometric realization) of quotient is equivalent to $M$, that is a collection $(P,M,\mathsf{G}, \rho)$ with a right action groupoid $
	P/\!/\mathsf{G} \in \mathsf{Grpd}(\mathbf{H})$:

	\[
	\begin{tikzcd}[column sep=4.2em]
		\cdots
		\arrow[r, shift left=1.5ex]
		\arrow[r, shift left=.5ex]
		\arrow[r, shift right=.5ex]
		\arrow[r, shift right=1.5ex]
		&
		P\times \mathsf G\times \mathsf G
		\arrow[r, shift left=1.2ex]
		\arrow[r]
		\arrow[r, shift right=1.2ex]
		&
		P\times \mathsf G
		\arrow[r, shift left=.7ex, "\rho"]
		\arrow[r, shift right=.7ex]
		&
		P
	\end{tikzcd}
	\]

	whose geometric realization gives an equivalence
	\[
	|	P/\!/\mathsf{G}|\simeq M.
	\]
\end{definition}

\begin{rem}
	Note, that from the right action and colimit  quotient requirement one can derive an equivalence $$\mathsf{sh}: P\times \mathsf{G}\xrightarrow{\simeq}P\times_M P\,$$

	which is called \underline{a shear map}.
\end{rem}
\begin{rem}\label{gbun.equiv}
	Using the universality of colimits and effectiveness of groupoid objects (the relevant Giraud axioms for $\infty$-topoi) the paper \cite{NikolausSchreiberStevenson2015} proved (for any $M \in \mathsf{ob}(\mathbf{H}))$ a natural equivalence of Kan simplicial sets
	\begin{equation}\label{enequiv}
		\mathsf{GBund}_{\mathsf{G}}(M)\simeq\mathsf{Map}_{\mathbf H}(M,\mathbf{B}\mathsf{G})
	\end{equation}

	coming from a construction
	\[
	P\simeq M\times_{\mathbf{B}\mathsf{G}}*\, .
	\]

	The left hand side of equivalences stands for $\infty$-groupoid of higher principal \mbox{$\mathsf{G}$-bundles} over $M$, the right hand side is the mapping space (for a construction see \cite{Lurie:0608040}) with $M$ as a source object and the classifying space of the group $\mathsf{G}$ as a target object.

	In this sense $\mathbf{B}\mathsf{G}$ is the moduli $\infty$-stack of $\mathsf{G}$-principal $\infty$-bundles. Moreover an equivalence (\ref{enequiv}) implies
	$\pi_0\mathsf{GBund}_{\mathsf{G}}(M)\cong H^1(M,\mathsf{G})$, so that the intrinsic first nonabelian higher sheaf cohomology data (given by cocycles $M\to \mathbf{B}\mathsf{G}$) precisely correspond to geometric principal $\infty$-bundles up to a principal $\mathsf{G}$-bundle $\infty$-equivalence.

\end{rem}

\subsection{Homotopy \texorpdfstring{$1$}{1}-category construction}
Because not only principal $\mathsf{G}$-bundle data but also higher principal connection data are encapsulated in a certain cohomology theory\cite{Schreiber2013Cohesive} we find very useful to recall some basics from constructing homotopy $1$-category of an $\infty$-category.

Now, we can recall a definition of \textit{homotopy category of an $\infty$-category}.

\begin{definition}\label{homotoofinftycat}
	Let $\mathcal{C}$ be an $\infty$-category (also named as a quasi-category). Its
	\underline{homotopy category} $\mathsf{Ho}(\mathcal{C})
	$
	is the $1$-category whose objects are the vertices of $\mathcal{C}$ and
	whose morphism-sets are given as a set of connected components of a mapping space $
	\mathsf{hom}_{\mathsf{Ho}(\mathcal{C})}(X,Y)
	=
	\pi_{0}\operatorname{Map}_{\mathcal{C}}(X,Y).$
\end{definition}

One can view morphisms as homotopy classes of edges
$f\colon X\to Y$ in the sense that two edges $f,g\colon X\to Y$ are homotopic if there exists
a $2$-simplex $\sigma\colon \Delta^{[2]}\to\mathcal{C}$ such that
\[
\mathsf{f}_{2}\sigma=f,
\qquad
\mathsf{f}_{1}\sigma=g,
\qquad
\mathsf{f}_{0}\sigma=\mathsf{d}_{0}Y.
\]
For classes $[f]\colon X\to Y$ and $[g]\colon Y\to Z$, choose a
$2$-simplex $\tau$ satisfying
\[
\mathsf{f}_{2}\tau=f,
\qquad
\mathsf{f}_{0}\tau=g,
\]
and define
\[
[g]\circ[f]:=[\mathsf{f}_{1}\tau].
\]
The quasi-category axioms imply that this composition is well defined,
associative, and unital. We will return to this and discuss it later (see section \ref{discuslateer}).

\subsection{Factorisation systems in higher topoi}\label{factopoi}

This part can be seen as a brief summary of $(-1)$-connected $(-1)$-truncated factorization technology described in \cite{Lurie:0608040}, \cite{nLabConnectedTruncatedFactorization}.

As will be shown later one cornerstone of this chapter and our work in general are factorisation systems in $\mathbf{H}$. For a concreteness let us assume (through the whole work) that $\mathbf{H}$ is a  cohesive \mbox{$(\infty, 1)$-topos} of smooth \mbox{$(\infty,1)$-stacks} over a $1$-site $\mathsf{Mfd}$ of smooth finite-dimensional manifolds. Note however, that all statements about factorisation technologies apply for an arbitrary higher topos.

Due to a general result \cite{Lurie:0608040} any morphism in $\mathbf{H}$ can be factorised on $n$-connected morphism followed by $n$-truncated one for $n \in \mathbb{N}_{0, -1,-2}$. For us the most relevant case will be $n=-1$. In this case we factorise any morphism onto $(\infty,1)$-effective epimorphisms followed by \mbox{$(\infty,1)$-monomorphisms}.

\begin{definition}\label{cechnerve}
	For any morphism $f:A \to B$ in $\mathbf{H}$ we can construct $(\infty,1)$-colimit of the \v{C}ech nerve simplicial object $\check{\mathsf{C}}(f) \in \mathsf{hom}_{\mathsf{sSet}}(\mathfrak{N}(\mathbf{\Delta})^{\mathsf{op}},\mathbf{H})$\,\footnote{The symbol $\mathfrak{N}$ is something what is called \textit{the coherent nerve}. It is a generalization of the (ordinary) nerve from $\mathsf{Set}$-enriched categories to $\mathsf{sSet}$-enriched categories.} which is built as an iterated sequence of \mbox{$(\infty,1)$-pullbacks}. In the first two degrees (where only objects ($0$-cells) and \mbox{$1$-morphisms}  ($1$-cells) are depicted) of this simplicial map the \v{C}ech nerve reads:

	\begin{equation}
		\begin{tikzcd}
			\dots \arrow[r, shift right=1.0 ex] \arrow[r,  shift left=1.0ex] \arrow[r, shift left=0.35 ex] \arrow[r, shift right=0.35 ex]	& A \times_B A \times_B A \arrow[r, shift right=0.8 ex] \arrow[r,  shift left=0.8ex] \arrow[r]  & A \times_B A  \arrow[r, shift right=0.5 ex] \arrow[r,  shift left=0.5ex] & A \ .
		\end{tikzcd}
	\end{equation}

	We call this object $1$-coimage\footnote{Terminology says that morphisms factorise in this $n$-connected and $n$-truncated factorisation system through $(n+2)$-coimage. Many authors use a different terminology and name these objects as \textit{images}, but we have not found it natural. Despite the both terms have distinct meaning in general, distinguishing between them in our case does not matter since they are isomorphic in $\mathbf{H}$.} of $f: A \to B$ and denote it as $\mathsf{coim}_1 (f)$.\footnote{In this document we also use a shorter notation $\mathsf{coim} (f)$ for the same object.}
\end{definition}

\begin{rem}
	For a general construction of the \v{C}ech nerve as being a Kan extension one can consult \cite{Lurie:0608040}.
\end{rem}

This object is always furnished with two canonical morphisms as discussed in this Lemma.

\begin{lemma}\label{facprop}
	Let us have any morphism $f:A \to B$ in $\mathbf{H}$. There is a morphism \mbox{$f^{\prime}: A \to \mathsf{coim}_1 (f)$} which is a morphism from colimiting cocone. It is always an $(\infty, 1)$-effective epimorphism. There is another cocone on the simplicial diagram above which is generated by $f: A \to B$.\,\footnote{Morphism $A \times_{B}A \to B $ is given as a composition $f \circ \mathsf{f}_{i}^{1}$, where $\mathsf{f}_{i}^{1}: A \times_B  A \to A$ is the $i$th face map (for $i\in \{0,1\}$) whatever $i$ we pick since the homotopy commutativity of the pullback square. And analogously for higher degrees of the simplicial object $\check{\mathsf{C}}(f)$.} It induces by the universal property of $(\infty,1)$-colimits a morphism $c_f: \mathsf{coim}_1 (f) \to B$. This morphism is a $(\infty,1)$-monomorphism. This can be seen as Remark 2.9.5. in \cite{FiorenzaRogersSchreiber2016Prequantization}. Moreover $f = c_f \circ f'$ in $\mathsf{Ho}(\mathbf{H})$.
\end{lemma}

This part can be seen in \cite{Lurie:0608040}.

\begin{rem}  For the reason of brevity we call these morphisms simply as effective epimorphisms and monomorphisms.
\end{rem}

\begin{lemma}\label{prprts}
	Assume we have three morphisms $f,g,h \in \mathbf{H}$ which satisfy $h = f \circ g$ $($in the homotopy category $\mathsf{Ho}(\mathbf{H})$$)$. Then there are some relations between them:
	\begin{itemize}
		\item If $f$ and $g$ are effective epimorphisms then $h$ is an effective epimorphisms.

		\item If $h$ is an effective epimorphism then $f$ is an effective epimorphism.

	\end{itemize}
\end{lemma}

\begin{lemma}\label{intersct}
	The intersection of the effective epimorphisms class with the monomorphisms class is exactly the class of isomorphisms.
\end{lemma}

\begin{lemma}\label{orthfact}
	As described in \cite{Lurie:0608040} the factorisation system described above is orthogonal. More precisely,
	for every homotopy coherent square
	\[
	\begin{tikzcd}
		A \arrow[r,"u"] \arrow[d,"f"']
		& B \arrow[d,"g"] \\
		C \arrow[r,"v"']
		& D
	\end{tikzcd}
	\]
	in \(\mathbf{H}\), with \(f\) an effective epimorphism and \(g\) a
	monomorphism, the space of diagonal fillers \(C\to B\) is contractible.
	Equivalently, regarding \(C\) and \(B\) as the objects of
	\(\mathbf{H}_{A//D}\) determined by the given square, we have
	\[
	\mathsf{Map}_{\mathbf{H}_{A//D}}(C,B)\simeq *.
	\]
\end{lemma}

\begin{rem}
	Let us emphasis (almost tautological fact) that whenever we have two morphisms $f_1, f_2: A\to B$ in $\mathbf{H}$ which are homotopic they both admit the same triple  $(C,a,b)$ where $a: A \to C$ is an effective epimorphism and $b: C \to B$ is a monomorphism such that $f = b \circ a$ in $\mathsf{Ho}(\mathbf{H})$. For that reason we can implicitly set only homotopy class of $f$ to speak about particular factorisation in $\mathbf{H}$.
\end{rem}

\begin{cor}[Of Lemma(\ref{orthfact})]\label{unikfak}
	Let us have any morphism $f:A \to B$ in $\mathsf{Ho}(\mathbf{H})$. There is up to a canonical isomorphism only one triple $(C, a,b)$ where $a: A \to C$ is an effective epimorphism and $b: C \to B$ is a monomorphism such that $f = b \circ a$ in $\mathsf{Ho}(\mathbf{H})$.
\end{cor}

\begin{proof}
	Assume we have two such triples $(C_1, a_1,b_1)$ and $(C_2, a_2,b_2)$. From the lifting property and the orthogonality we get a unique homotopy class of morphisms $d: C_1 \to C_2$. From Lemma (\ref{prprts}) we might deduce that $d$ has to be an effective epimorphism and also a monomorphism. From  Lemma (\ref{intersct}) we know that it has to be an isomorphism.
\end{proof}

\section{Flat principal connections in a higher cohesive topos}

We start this section with an outline of the basic characteristics of any (higher) cohesive topos. Such a structure will help to define further definitions and allow us to formulate follow-up statements.
\\

\subsection{Useful flashes from cohesive topoi}

All auxiliary definitions as well as the definition of $\infty$-topos itself are taken from \cite{Lurie:0608040}, \cite{Rezk2019HigherToposLectures}. See there for further specification of a terminology used below.  The theory of cohesion provided below is taken from \cite{Schreiber2013Cohesive}. For a further elaboration on this topic look there.

In the definition below we assume arbitrary $(\infty,1)$-topos $\mathbf{T}$.
\begin{definition}\label{trunadjun}
	A \underline{cohesive structure on an $(\infty,1)$-topos} $\mathbf{T}$ relative to the base $\operatorname{\mathsf{\infty}- \mathsf{Grpd}}$, the \mbox{$(\infty,1)$-category} of $\infty$-groupoids (also called the category of spaces), is a quadruple of adjoint \mbox{$(\infty,1)$-functors}
	$$  \Pi  \dashv \mathsf{Disc} \dashv \Gamma \dashv \mathsf{coDisc}: \mathbf{T} \leftrightarrows \operatorname{\mathsf{\infty}- \mathsf{Grpd}}  ,$$

	where $\Gamma: \mathbf{T} \rightarrow \operatorname{\mathsf{\infty}- \mathsf{Grpd}} $ is  a global section $(\infty,1)$-geometric morphism and $\Pi: \mathbf{T} \rightarrow \operatorname{\mathsf{\infty}- \mathsf{Grpd}}$ preserves finite $(\infty,1)$-products.

\end{definition}

\begin{rem}
	Within the context of $(\infty,1)$-categories people call objects of $\operatorname{\mathsf{\infty}- \mathsf{Grpd}} $ as \underline{spaces}. In some places we use this terminology as well.
\end{rem}

\begin{rem}
	Let us remark that $(\infty, 1)$-functors $\mathsf{Disc}$ and $\mathsf{coDisc}$ are both fully faithful in any cohesive $\infty$-topos. \cite{Schreiber2013Cohesive}
\end{rem}

Having these data we can construct the following.

\begin{definition}
	In any cohesive $(\infty,1)$-topos $\mathbf{T}$ there is canonically given $(\infty, 1)$-adjunction \mbox{$\mathbf{\Pi} \dashv \flat: \mathbf{T} \leftrightarrows \mathbf{T}$}, where $\mathbf{\Pi} := \mathsf{Disc} \circ \Pi$ and $\flat:= \mathsf{Disc} \circ \Gamma$.
\end{definition}

Now the definition of a principal flat connection which will be used.

\subsection{Formulation of the principal connection theory}\label{formulprinc}

Most of the definitions given in this part can be found in \cite{Schreiber2013Cohesive}.

\begin{definition}
	Assume $\mathsf{G}$ is a group object in $\mathbf{T}$ and $M$ is an arbitrary object of $\mathbf{T}$. A \mbox{$\mathsf{G}$-principal} flat connection over $M$ internal to the cohesive $(\infty,1)$-topos $\mathbf{T}$ is an element of the set $\pi_0 \mathsf{Map}_{\mathbf{T}}(M, \flat \mathbf{B}\mathsf{G})$\footnote{We define  $\mathsf{hom}_{\mathsf{Ho}(\mathbf{T})}(A,B):=\pi_0 \mathsf{Map}_{\mathbf{T}}(A,B)$.}.
\end{definition}

\begin{rem}
	Besides the flat higher connection theory there is also developed a non-flat (so called \textit{curved}) higher connection theory in terms of computing  certain cohomology groups. Conceptually, it amounts to replacing $\flat \mathbf{B}\mathsf{G}$ with the object $\mathbf{B}\mathsf{G}_{\mathrm{conn}}$ representing the full differential refined coefficient derived from $\mathbf{B}\mathsf{G}$.\cite{Schreiber2013Cohesive} In this work we exclusively stick to the theory being built on $\flat \mathbf{B}\mathsf{G}$, since there is no direct analogy of adjunction $\mathbf{\Pi} \dashv \flat: \mathbf{T} \rightleftarrows \mathbf{T}$ in the curved case.
\end{rem}

The object $ \mathbf{B}\mathsf{G} \in \mathbf{T}$ is a delooping (computed as a $(\infty,1)$-colimit)  of an internal group object $\mathsf{G}$ viewed as an one-object $1$-groupoid  $$*// \mathsf{G}$$ called \textit{the action groupoid}. This object is associated to the trivial action of $\mathsf{G}$ on a terminal object *. Concretely, $*// \mathsf{G}$ is a simplicial object internal to $\mathbf{T}$ which is given as a (coherent) nerve of a $1$-groupoid

\[
\begin{tikzcd}[
	column sep=huge,
	cells={nodes={scale=1.15, transform shape}},
	arrows={line width=0.45pt}
	]
	&
	\mathsf{G} \times \mathsf{G}
	\arrow[r, shift left=1.8ex, "{pr_1}"]
	\arrow[r, "{\mu}"{description, yshift=1.2ex}]
	\arrow[r, shift right=1.8ex, "{pr}"']
	&
	\mathsf{G}
	\arrow[r, shift left=1.3ex, "{pr}"]
	\arrow[r, shift right=1.3ex, "{pr}"']
	&
	* \, .
\end{tikzcd}
\]

\textit{Observation}: This definition exactly reproduces the flat differential cohomology theory in $\mathbf{T}$ with the coefficient object $\mathbf{B}\mathsf{G}$. Moreover due to the cohesive adjunction of $(\infty,1)$-endofunctors $\mathbf{\Pi} \dashv \flat: \mathbf{T} \rightleftarrows \mathbf{T}$ we can rephrase this as to be an element of the set $\pi_0 \mathsf{Map}_{\mathbf{T}}(\mathbf{ \Pi}(M), \mathbf{B}\mathsf{G})$ (let us denote $\nabla$ as a generic element).
\\

\begin{rem}
	As an important fact for future considerations (without giving further details) is that  $\mathbf{H}$ has a cohesive structure. See \cite{Schreiber2013Cohesive}.
\end{rem}

	\begin{lemma}[U. Schreiber, personal communication]\label{effepi}
		Let us assume $M \in \mathsf{ob}(\mathsf{Mfd})$ a smooth finite-dimensional manifold viewed as a \mbox{$0$-truncated} object of $\mathbf{H}$. Then the space $\tau_0(M)$ is isomorphic to $M$ and $\tau_0 (\mathbf{\Pi}(M))$ is isomorphic to the set of smooth path components of $M$ viewed as an object of $\mathbf{H}_{\leq 0}$. Moreover the unit of the shape-discrete $(\infty,1)$-adjunction $\Pi \dashv \mathsf{Disc}$ written as

		$$i_M: M \to \mathbf{\Pi}(M)$$

		is an $(\infty, 1)$-effective epimorphism.
	\end{lemma}

	\begin{proof}
		Since \(M\) is \(0\)-truncated, the unit of the truncation adjunction
		induces a canonical equivalence
		\[
		M \xrightarrow{\simeq} \tau_0(M).
		\]

		We first observe that, for every \(K\in\mathcal S :=
		\operatorname{\mathsf{\infty}\text{-}\mathsf{Grpd}}\),
		\[
		\tau_0\bigl(\mathsf{Disc}(K)\bigr)
		\simeq
		\mathsf{Disc}\bigl(\pi_0K\bigr).
		\]
		Indeed, if \(Z\in\mathbf H_{\leq 0}\), then \(\Gamma Z\) is a
		\(0\)-truncated space, since the right adjoint \(\Gamma\) preserves
		limits and hence truncated objects. Consequently, the adjunction
		\(\mathsf{Disc}\dashv\Gamma\) and the universal property of
		\(\pi_0K\) give natural equivalences
		\[
		\begin{aligned}
			\mathsf{Map}_{\mathbf H}\bigl(\mathsf{Disc}(K),Z\bigr)
			&\simeq
			\mathsf{Map}_{\mathcal S}\bigl(K,\Gamma Z\bigr) \\
			&\simeq
			\mathsf{Map}_{\mathcal S}\bigl(\pi_0K,\Gamma Z\bigr) \\
			&\simeq
			\mathsf{Map}_{\mathbf H}
			\bigl(\mathsf{Disc}(\pi_0K),Z\bigr).
		\end{aligned}
		\]
		The asserted equivalence therefore follows from the universal
		property of \(0\)-truncation. Applied to \(K=\Pi M\), it yields
		\[
		\tau_0\bigl(\mathbf{\Pi}(M)\bigr)
		\simeq
		\mathsf{Disc}\bigl(\pi_0(\Pi M)\bigr).
		\]

		It remains to identify \(\pi_0(\Pi M)\). Let $\pi_0^{\mathrm{sm}}(M)$
		be the set of smooth path components of \(M\). For every set \(S\),
		regarded as a discrete space, the adjunction
		\(\Pi\dashv\mathsf{Disc}\) gives natural bijections
		\[
		\begin{aligned}
			\mathsf{Hom}_{\mathsf{Set}}
			\bigl(\pi_0(\Pi M),S\bigr)
			&\cong
			\pi_0\mathsf{Map}_{\mathcal S}(\Pi M,S) \\
			&\cong
			\pi_0\mathsf{Map}_{\mathbf H}
			\bigl(M,\mathsf{Disc}(S)\bigr).
		\end{aligned}
		\]
		Morphisms \(M\to\mathsf{Disc}(S)\) are precisely locally constant
		\(S\)-valued functions on \(M\). Such functions are equivalently
		functions \(\pi_0^{\mathrm{sm}}(M)\to S\). To see this, recall that every point of \(M\)
		has a coordinate neighbourhood with convex image and hence a
		neighbourhood smoothly path-connected to that point. Smooth path
		components are therefore open. Since every connected component is
		a disjoint union of open smooth path components, connectedness
		implies that it consists of exactly one such component. Thus
		\[
		\pi_0\mathsf{Map}_{\mathbf H}
		\bigl(M,\mathsf{Disc}(S)\bigr)
		\cong
		\mathsf{Hom}_{\mathsf{Set}}(\pi_0^{\mathrm{sm}}(M),S).
		\]
		Naturality in \(S\) and the Yoneda lemma now imply
		\[
		\pi_0(\Pi M)\cong \pi_0^{\mathrm{sm}}(M),
		\]
		and hence
		\[
		\tau_0\bigl(\mathbf{\Pi}(M)\bigr)
		\simeq
		\mathsf{Disc}\bigl(\pi_0^{\mathrm{sm}}(M)\bigr).
		\]

		Under the identifications above, the \(0\)-truncation of the unit
		\(i_M\colon M\to\mathbf{\Pi}(M)\) is the component projection
		\[
		q_M\colon
		M\longrightarrow
		\mathsf{Disc}(\pi_0^{\mathrm{sm}}(M)),
		\qquad
		x\longmapsto[x].
		\]
		This morphism is an epimorphism. As to see it, choose for every \(c\in \pi_0^{\mathrm{sm}}(M)\)
		a representative \(x_c\in M\). Since \(\mathsf{Disc}\), being left
		adjoint to \(\Gamma\), preserves coproducts, the maps
		\(x_c\colon *\to M\) assemble to a morphism
		\[
		s\colon
		\mathsf{Disc}(\pi_0^{\mathrm{sm}}(M))
		\simeq
		\coprod_{c\in \pi_0^{\mathrm{sm}}(M)}*
		\longrightarrow M
		\]
		satisfying \(q_M\circ s=\operatorname{id}_{\mathsf{Disc}(\pi_0^{\mathrm{sm}}(M))}\).
		Thus \(q_M=\tau_0(i_M)\) is a split epimorphism, hence an epimorphism,
		in the ordinary topos \(\mathbf H_{\leq0}\).

		Finally, a morphism in an \(\infty\)-topos is an effective
		epimorphism if and only if its \(0\)-truncation is an epimorphism in
		the ordinary topos of \(0\)-truncated objects
		\cite[Proposition~7.2.1.14]{Lurie:0608040}. Since
		\(\tau_0(i_M)=q_M\) is an epimorphism, the unit
		\[
		i_M\colon M\longrightarrow\mathbf{\Pi}(M)
		\]
		is an \((\infty,1)\)-effective epimorphism.
	\end{proof}

For any connection $\tilde{\nabla}: M \to \flat \mathbf{B}\mathsf{G}$ (morphism in $\mathsf{Ho}(\mathbf{H})$) post-composed with a canonical co-unit $\eta_{\mathbf{B}\mathsf{G}}$ of the adjunction $\mathsf{Disc} \dashv \Gamma$ (functorialy pushed to its homotopy category $\mathsf{Ho}(\mathbf{H})$) we get a morphism $\tilde{g}: M \to \mathbf{B}\mathsf{G}$. This morphism characterises certain connected component of the equivalence groupoid of $\mathsf{G}$-principal bundles internal to $\mathbf{H}$. We can call an arbitrary object from this connected component a $\mathsf{G}$\textit{-principal bundle associated to a morphism} $\tilde{\nabla} \in \pi_0 \mathsf{Map}_{\mathbf{H}}( M, \flat \mathbf{B}\mathsf{G})$.  See \cite{NikolausSchreiberStevenson2015}, \cite{NSS2}.
\\

Pictorially:

\[\begin{tikzcd}[column sep=small]
M \ar[dr, dashed,  "\tilde{\nabla}"'] \ar[rr, "\tilde{g}"]& &  \mathbf{B}\mathsf{G}    \\
& \flat\mathbf{B}\mathsf{G} \ar[ur, "\eta_{\mathbf{B}\mathsf{G} }"'] &
\end{tikzcd}\]

The next part deals with a question how to recognise $\mathsf{G}$-principal bundles in the dual picture given by the mentioned adjunction $\mathbf{\Pi} \dashv \flat$.

\begin{definition}
A $\mathsf{G}$-principal bundle associated to a morphism $\nabla \in \pi_0 \mathsf{Map}_{\mathbf{H}}(\mathbf{ \Pi}(M), \mathbf{B}\mathsf{G})$ is an element $g \in \pi_0 \mathsf{Map}_{\mathbf{H}}(M, \mathbf{B}\mathsf{G})$ obtained from a composition $g := \nabla \circ i_M$, for $i_M$ viewed as a morphism in $\mathsf{Ho}(\mathbf{H})$.
\end{definition}

\begin{lemma}\label{exte}
Whenever morphisms $\tilde{\nabla} \in \pi_0 \mathsf{Map}_{\mathbf{H}}( M, \flat \mathbf{B}\mathsf{G})$ and	$\nabla \in \pi_0 \mathsf{Map}_{\mathbf{H}}(\mathbf{ \Pi}(M), \mathbf{B}\mathsf{G})$ are related by the (homotopy version of the) adjunction $\mathbf{\Pi} \dashv \flat$ their associated $\mathsf{G}$-principal bundles are given by the same element of $\pi_0 \mathsf{Map}_{\mathbf{H}}(M, \mathbf{B}\mathsf{G})$. And we can call it simply an underlying $\mathsf{G}$-principal bundle to a connection.
\end{lemma}

\begin{proof}
Let us write $\mathcal{S}$ for the
	$(\infty,1)$-category of spaces. Recall the adjunctions
	\[
	\Pi:\mathbf{H}\rightleftarrows\mathcal{S}:\mathsf{Disc},
	\qquad
	\mathsf{Disc}:\mathcal{S}\rightleftarrows\mathbf{H}:\Gamma,
	\]
	with $\Pi\dashv\mathsf{Disc}\dashv\Gamma$. Denote by
	\[
	i:\id_{\mathbf{H}}\longrightarrow\mathsf{Disc}\circ\Pi
	\]
	the unit of $\Pi\dashv\mathsf{Disc}$, and by
	\[
	\xi:\id_{\mathcal{S}}\longrightarrow\Gamma\circ\mathsf{Disc},
	\qquad
	\eta:\mathsf{Disc}\circ\Gamma\longrightarrow\id_{\mathbf{H}}
	\]
	the unit and counit, respectively, of
	$\mathsf{Disc}\dashv\Gamma$. Thus $i_M$ and $\eta_{\mathbf{B}\mathsf{G}}$ agree
	with the notation used in the definitions of the two
	associated bundles.

	The canonical adjunction
	$\mathbf{\Pi}=\mathsf{Disc}\circ\Pi\dashv
	\mathsf{Disc}\circ\Gamma=\flat$ is given by the composite
	of the natural equivalences
	\[
	\begin{aligned}
		\mathsf{Map}_{\mathbf{H}}
		\bigl(\mathsf{Disc}(\Pi M),\mathbf{B}\mathsf{G}\bigr)
		&\simeq
		\mathsf{Map}_{\mathcal{S}}(\Pi M,\Gamma \mathbf{B}\mathsf{G})\\
		&\simeq
		\mathsf{Map}_{\mathbf{H}}
		\bigl(M,\mathsf{Disc}(\Gamma \mathbf{B}\mathsf{G})\bigr).
	\end{aligned}
	\]
	Choose representatives of the given homotopy classes and
	denote them by the same symbols. Under the first equivalence,
	$\nabla$ corresponds to
	\[
	\overline{\nabla}
	:=\Gamma(\nabla)\circ\xi_{\Pi M}:
	\Pi M\longrightarrow\Gamma \mathbf{B}\mathsf{G}.
	\]
	Under the second equivalence, this morphism corresponds to
	$\mathsf{Disc}(\overline{\nabla})\circ i_M$. Since
	$\tilde{\nabla}$ and $\nabla$ are adjoint at the level of
	homotopy classes, it follows that
	\begin{equation}\label{exte-adjoint-formula}
		\tilde{\nabla}
		\simeq
		\mathsf{Disc}\bigl(\Gamma(\nabla)\bigr)
		\circ\mathsf{Disc}(\xi_{\Pi M})\circ i_M.
	\end{equation}

	Naturality of the counit $\eta$ at
	$\nabla:\mathsf{Disc}(\Pi M)\to \mathbf{B}\mathsf{G}$ gives
	\[
	\eta_{\mathbf{B}\mathsf{G}}\circ\mathsf{Disc}\bigl(\Gamma(\nabla)\bigr)
	\simeq
	\nabla\circ\eta_{\mathsf{Disc}(\Pi M)}.
	\]
	Moreover, the triangle identity for
	$\mathsf{Disc}\dashv\Gamma$, evaluated at $\Pi M$, is
	\[
	\eta_{\mathsf{Disc}(\Pi M)}
	\circ\mathsf{Disc}(\xi_{\Pi M})
	\simeq
	\id_{\mathsf{Disc}(\Pi M)}.
	\]
	Combining these two homotopies with
	\eqref{exte-adjoint-formula}, we obtain
	\[
	\begin{aligned}
		\eta_{\mathbf{B}\mathsf{G}}\circ\tilde{\nabla}
		&\simeq
		\eta_{\mathbf{B}\mathsf{G}}\circ\mathsf{Disc}\bigl(\Gamma(\nabla)\bigr)
		\circ\mathsf{Disc}(\xi_{\Pi M})\circ i_M\\
		&\simeq
		\nabla\circ\eta_{\mathsf{Disc}(\Pi M)}
		\circ\mathsf{Disc}(\xi_{\Pi M})\circ i_M\\
		&\simeq
		\nabla\circ i_M.
	\end{aligned}
	\]
	Consequently,
	\[
	\bigl[\eta_{\mathbf{B}\mathsf{G}}\circ\tilde{\nabla}\bigr]
	=
	\bigl[\nabla\circ i_M\bigr]
	\quad\text{in}\quad
	\pi_0\mathsf{Map}_{\mathbf{H}}
	\bigl(M,\mathbf{B}\mathsf{G}\bigr).
	\]
	By the definitions of the associated principal bundles,
	these are precisely their classifying morphisms. Hence the
	two constructions determine the same equivalence class of
	$\mathsf{G}$-principal bundles, which may be called the
	underlying principal bundle of the connection.
\end{proof}

\subsection{The orthogonal factorisation on the scene}

Now, we can apply the orthogonal factorisation technology to the theory of connections. Let us have a morphism $\nabla: \mathbf{\Pi}(M)	 \to \mathbf{B}\mathsf{G}$ and suppose that its underlying principal \mbox{$\mathsf{G}$-bundle} is given by $g: M \to \mathbf{B}\mathsf{G}$, meaning that we have $g = \nabla \circ i_M$ in $ \mathsf{Ho}(\mathbf{H})$. Then we have a sequence

\[\begin{tikzcd}[column sep=small]
M \ar[rr, "i_M"]&   &\mathbf{\Pi}(M)	 \ar[rr, "\nabla"]& &\mathbf{B}\mathsf{G}&\,,
\end{tikzcd}\]

which can be factorised due to the guaranteed existence (Lemma (\ref{facprop})) of \mbox{$(-1)$-connected} and $(-1)$-truncated decomposition of any morphism in $\mathbf{H}$  as follows

\begin{equation}\label{eq:factorisation-diagram}
\begin{tikzcd}[sep=small]
	M \ar[rr, "i_M"] \ar[dr,twoheadrightarrow, "(i_M)'"' ]&  &\mathbf{\Pi}(M)	 \ar[dr,twoheadrightarrow, "\nabla'" ] \ar[rr, "\nabla"]&  &\mathbf{B}\mathsf{G} &
	\\
	& \mathsf{coim}_1(i) \ar[dr,twoheadrightarrow, "(\nabla' \circ c_{i_M})'" '] \ar[ur,hookrightarrow, "c_{i_M}"' ] &  & \mathsf{coim}_1(\nabla) \ar[ur,hookrightarrow, "c_{\nabla}"' ] &
	\\
	&  & \mathsf{coim}_1(g)  \ar[ur,hookrightarrow, "c_{(\nabla' \circ c_{i_M})}"' ]  &    &
\end{tikzcd}\, .
\end{equation}

Moreover, from the orthogonality property (Lemma\,(\ref{orthfact})) we know that this factorisation is unique (up to a unique isomorphism) in the homotopy category $\mathsf{Ho}(\mathbf{H})$.

An important lemma is the following one.

\begin{lemma}[U. Schreiber, personal communication]\label{implem}

If $M \in \mathsf{ob}(\mathsf{Mfd})$ viewed as a \mbox{$0$-truncated} object of $\mathbf{H}$, then $c_{(\nabla' \circ c_{i_M})}: \mathsf{coim}_1(g) \to \mathsf{coim}_1(\nabla)$ is an isomorphism in $ \mathsf{Ho}(\mathbf{H})$.

\end{lemma}

\begin{proof}
From the strict commutativity of mono-epi decompositions in  $ \mathsf{Ho}(\mathbf{H})$ we can read from the picture (\ref{eq:factorisation-diagram}) directly

$$\nabla' \circ i_M =     c_{(\nabla' \circ c_{i_M})} \circ (\nabla' \circ c_{i_M})' \circ (i_M)' .$$

Since we know that for $M$ being an ordinary manifold the morphism $i_M$ is an effective epimorphism (\ref{effepi}), we can utilise Lemma (\ref{prprts}) to observe that $\nabla' \circ i_M$ and \mbox{$(\nabla' \circ c_{i_M})' \circ (i_M)' $} are  effective epimorphisms and thus (again from (\ref{prprts})) the morphism $c_{(\nabla' \circ c_{i_M})}$ is an effective epimorphism as well. We have that $c_{(\nabla' \circ c_{i_M})}$ is an monomorphism and an effective epimorphism so we can finally argue (from Lemma \ref{intersct}) that $c_{(\nabla' \circ c_{i_M})}$ is an isomorphism.
\end{proof}

\begin{rem} Simply speaking we have shown that any such $\nabla$ factorises onto an effective epimorphism $\nabla^{\prime}: \mathbf{\Pi}(M)	 \twoheadrightarrow \mathsf{coim}(g)$ and a monomorphism $\mathsf{c}_g: \mathsf{coim}(g) \hookrightarrow \mathbf{B}\mathsf{G}$, where $g$ is a composition $M \to \mathbf{\Pi}(M)	 \to \mathbf{B}\mathsf{G}$ in $\mathsf{Ho}(\mathbf{H})$.
\end{rem}

\subsection{\texorpdfstring{Introduction to $1$-groupoidal objects in $\mathbf{H}$}{Introduction to 1-groupoidal objects in H}}

Our broader motivation is to extend the classical Atiyah
correspondence between flat principal connections and
splittings of the short exact Atiyah sequence in the category
of Lie algebroids to the setting of higher differential
geometry. Ultimately, we seek to construct a
\textbf{generalised Atiyah sequence} of $L_\infty$-algebroids
and relate its homotopy splittings to flat higher principal
connections. This programme is also pursued in~\cite{BorstenEtAl2026HigherConnections}. As a first step towards this goal, we formulate
the corresponding lifting problem for groupoid objects
internal to $\mathbf{H}$, with a view to subsequently applying
a suitable higher differentiation functor.
See also \cite{Lurie2013Formal,nLabFormalSmoothInfinityGroupoid}.

For later purposes we recall the following definition. This part follows \cite{Lurie:0608040}.
\begin{definition}\label{foldefpurpos}
	The \emph{arrow $\infty$-category of $\mathbf H$} is the
	functor $\infty$-category
	$\mathbf H^{\Delta[1]}:=\mathsf{Fun}(\Delta^{[1]},\mathbf H)$,
	whose $n$-simplices are given by
	\[
	\bigl(\mathbf H^{\Delta[1]}\bigr)_n
	=
	\mathsf{hom}_{\mathsf{sSet}}
	\bigl(\Delta^{[n]}\times\Delta^{[1]},\mathbf H\bigr).
	\]
	Its objects are morphisms in $\mathbf H$, and a morphism
	$u:p\to q$ between two objects
	$p:X\to Y$ and $q:X'\to Y'$ is a homotopy coherent square
	\[
	\begin{tikzcd}
		X \arrow[r,"\alpha_u"] \arrow[d,"p"']
		\arrow[dr,"\delta_u" description]
		& X' \arrow[d,"q"] \\
		Y \arrow[r,"\beta_u"']
		& Y'
	\end{tikzcd}
	\]
	represented by a simplicial map
	$u:\Delta^{[1]}\times\Delta^{[1]}\to\mathbf H$
	whose restrictions to $\{0\}\times\Delta^{[1]}$ and
	$\{1\}\times\Delta^{[1]}$ are $p$ and $q$, respectively.

	Explicitly, the decomposition of $\Delta^{[1]}\times\Delta^{[1]}$
	into two $2$-simplices sharing a common diagonal identifies
	such a morphism with a quintuple
	\[
	(\alpha_u,\beta_u,\delta_u,\sigma_u^q,\sigma_u^p),
	\]
	where $\alpha_u,\beta_u,\delta_u$ are the edges displayed
	above and $\sigma_u^q,\sigma_u^p\in\mathbf H_2$ satisfy
	\[
	\begin{aligned}
		(\mathsf f_2\sigma_u^q,\mathsf f_0\sigma_u^q,
		\mathsf f_1\sigma_u^q)
		&=(\alpha_u,q,\delta_u),\\
		(\mathsf f_2\sigma_u^p,\mathsf f_0\sigma_u^p,
		\mathsf f_1\sigma_u^p)
		&=(p,\beta_u,\delta_u).
	\end{aligned}
	\]
	In particular, the resulting square in
	$\mathsf{Ho}(\mathbf H)$ commutes, since
	\[
	[q]\circ[\alpha_u]
	=
	[\delta_u]
	=
	[\beta_u]\circ[p].
	\]
\end{definition}

The first step in our search for a data relevant in higher connection theory is making an observation relating groupoids with a full subcategory of an arrow category of $\mathbf{H}$.  This is again taken from  \cite{Lurie:0608040}.

\begin{prop}\label{rimark}
There is an $(\infty, 1)$-equivalence between $(\infty,1)$-category of $1$-groupoidal objects in $\mathbf{H}$ and the full $(\infty,1)$-subcategory of an arrow category $\mathbf{H}^{\mathbf{\Delta}^{[1]}}$ consisting of an effective epimorphisms (denoted as $\mathbf{H}^{\mathbf{\Delta}^{[1]}}_{\mathsf{\operatorname{eff-epi}}}$):

$$ \check{\mathsf{C}}(-): \mathbf{H}^{\Delta^{[1]}}_{\mathsf{\operatorname{eff-epi}}} \leftrightarrows  \mathsf{Grpd}(\mathbf{H}): \mathsf{U}  \ ,$$

where $\mathsf{U}(\mathbb{A}):= (\mathbb{A}_0 \to \mathsf{colim}(\mathbb{A}))$.
\\

\end{prop}

Let us follow-up with some necessary notation and terminology.
\begin{definition}\label{definition}

In the spirit of the equivalence (\ref{rimark}) we associate an $1$-groupoid object to the effective epimorphism \mbox{$i_M: M \twoheadrightarrow \mathbf{\Pi}(M)$}. We will denote this object as $\mathbb{P}(M)$ and call it \textbf{a higher fundamental groupoid} .

An \mbox{$1$-groupoid} object in $\mathbf{H}$ associated with $g': M \twoheadrightarrow \mathsf{coim}_1(g)$  will be denoted $\mathbb{A}\mathbbm{t}(g)$ and called \textbf{a higher Atiyah groupoid} associated with $g$.

Since every non-empty object in $\mathbf{H}$ is inhabited the terminal morphism $M \to *$ assigned to a non-empty $M$ is an effective epimorphism. Therefore we can associate an $1$-groupoid object $\mathbb{P}\mathbbm{air}(M)$ to any such $M$. This will be called \textbf{a higher pair groupoid}.
\end{definition}

\begin{rem} All these $1$-groupoid objects can be translated back from effective epimorphisms to certain simplicial objects in $\mathbf{H}$ without changing symbols dedicated to them as \ref{rimark} suggests.
\end{rem}

\begin{rem}
In our work we might use the expression \emph{groupoid} in two different (but strongly related) meanings. Here, what are called "groupoids" are $1$-groupoidal objects in a higher topos $\mathbf{H}$. On the other hand we will encounter certain simplicial objects with values in some suitable $1$-categories (typically finite-dimensional smooth manifolds) which are incarnations of groupoid presentations of some higher geometric stacks with atlases. However,  the distinction should be always clear from the particular context.
\end{rem}

\begin{rem}
In the literature it is customary to use a notation $\mathbb{A}_{-1}$ for  $\mathsf{colim}(\mathbb{A})$ and we will stick to it.
\end{rem}

\begin{rem} \label{baaj}
Due to this correspondence  we know that these two operations are mutual set inverses on hom-sets between their homotopy categories, that is

$$ \mathsf{Ho}(\check{\mathsf{C}}(-)): \mathsf{Ho}(\mathbf{H}^{\Delta^{[1]}}_{\mathsf{\operatorname{eff-epi}}}) \leftrightarrows  \mathsf{Ho}(\mathsf{Grpd}(\mathbf{H})): \mathsf{Ho}(\mathsf{U})  \ $$

are $1$-equivalences of $1$-categories.
\end{rem}

\subsection{Homotopy lifts and truncated homotopy lifts in \texorpdfstring{$\mathbf{H}^{\Delta^{[1]}}_{\mathrm{eff-epi}}$}{the effective epimorphism category of H}}\label{discuslateer}

\textit{Notational warning}. Quite unusually we are going to use symbols $\mathsf{f}_i$  for $i$th face map and $\mathsf{d}_i$ for $i$th degeneracy map as structural maps contained in simplicial objects. This notation is drawn from articles we were initially inspired the most. Among others \cite{JurcoSaemannWolf2016}, \cite{JurcoSaemannWolf2015Semistrict}.

For purposes of this part we make do with any quasi-category, not necessarily (higher) topos nor equipped with the cohesive structure. Let us denote such an arbitrary quasi-category $\mathbf{C}$.

A homotopy coherent square in a quasi-category \(\mathbf C\) gives
a commutative square in \(\mathsf{Ho}(\mathbf C)\). Passing to the
homotopy class of the entire square can retain more information
than passing to the homotopy classes of its sides. We compare
the two lifting problems that arise from this distinction. The following part is heavily inspired by
\cite{RiehlVerity2015}, where the authors proved even a stronger version of our Proposition \ref{evenstrong}.
\begin{definition}\label{defcompoo}
	For composable edges \(a:x\to y\) and \(b:y\to z\) in \(\mathbf C\),
	a filler \(\sigma\) of the inner horn determined by \(a,b\) gives
	a composite \(b\circ_\sigma a:=\mathsf f_1\sigma\), where
	\(\mathsf f_2\sigma=a\) and \(\mathsf f_0\sigma=b\).
\end{definition}
By the composition rule in \(\mathsf{Ho}(\mathbf C)\),
\[
[b\circ_\sigma a]=[b]\circ[a].
\]
Thus the class of the composite is independent of the filler and
of the representatives of \([a]\) and \([b]\). To glue two triangles
into a square, we need a common diagonal. The following criterion
allows us to prescribe the edge representing that diagonal.
\begin{prop}\label{compolo}\label{assignall}
	Let \(a:x\to y\), \(b:y\to z\) and \(c:x\to z\) be edges of
	\(\mathbf C\). Then \([c]=[b]\circ[a]\) in
	\(\mathsf{Ho}(\mathbf C)\) if and only if there exists a
	\(2\)-simplex \(\tau\) with
	\[
	(\mathsf f_2\tau,\mathsf f_0\tau,\mathsf f_1\tau)=(a,b,c).
	\]
\end{prop}
\begin{proof}
	One implication is the composition rule. Conversely, suppose
	\([c]=[b]\circ[a]\) and choose a filler \(\sigma\) for \(a,b\).
	Since \(h:=\mathsf f_1\sigma\) represents \([c]\), there is a
	right homotopy \(H\) with
	\((\mathsf f_2H,\mathsf f_1H,\mathsf f_0H)
	=(h,c,\mathsf d_0z)\).
	These data determine a horn \(\Lambda^{[3]}_2\) on the vertices
	\(x,y,z,z\). Choose a filler \(\omega\) with
	\[
	\mathsf f_3\omega=\sigma,\qquad
	\mathsf f_1\omega=H,\qquad
	\mathsf f_0\omega=\mathsf d_1b.
	\]
	Then \(\tau=\mathsf f_2\omega\) has the prescribed edges.
\end{proof}
\begin{rem}\label{remarkinho}\label{thisrefprop}
	A similar horn argument compares composites directly.
	Suppose \(\sigma,\sigma'\) fill the horns determined by
	\((a,b)\) and \((a,b')\), respectively, and let \(K\) be
	a right homotopy from \(b\) to \(b'\). Choose a filler \(\xi\)
	of the horn \(\Lambda^{[3]}_1\) with
	\[
	\mathsf f_3\xi=\sigma,\qquad
	\mathsf f_2\xi=\sigma',\qquad
	\mathsf f_0\xi=K.
	\]
	Then \(\mathsf f_1\xi\) is a right homotopy from
	\(b\circ_\sigma a\) to \(b'\circ_{\sigma'}a\).
	Taking \(b'=b\) and \(K=\mathsf d_1b\) gives a homotopy
	between the composites arising from two fillers of the same horn.
\end{rem}
We write \((\mathsf{Ho}(\mathbf C))^{\Delta^{[1]}}\) for the
ordinary arrow category of \(\mathsf{Ho}(\mathbf C)\).
The first definition uses homotopy classes of coherent squares,
whereas the second uses commutative squares in the homotopy category.
In both definitions \(A,B,C\) denote arrows.
\begin{definition}\label{homolift}
	Let us assume an $(\infty,1)$-category $\mathbf{C}$ and its $(\infty,1)$-arrow-category $\mathbf{C}^{\Delta^{[1]}}$. We call a morphism $\ell: A\to B$ in $\mathsf{Ho}(\mathbf{C}^{\Delta^{[1]}})$ fitting into a strictly commutative diagram
	\[
	\begin{tikzcd}[
		row sep=3.2em,
		column sep=3.8em
		]
		A
		\arrow[r, "\ell"]
		\arrow[dr, swap, "f"]
		&
		B
		\arrow[d, "g"]
		\\
		&
		C
	\end{tikzcd}
	\]
	\textbf{a homotopy lift} of $f: A\to C$ along $g:B\to C $ in $\mathbf{C}^{\Delta^{[1]}}$.
\end{definition}
\begin{definition}\label{trunliftextens}
	A morphism $\ell: A\to B$ in $(\mathsf{Ho}(\mathbf{C}))^{\Delta^{[1]}}$ satisfying $$f = g\circ \ell$$ for $f: A\to C$ and $g: B\to C$ morphisms in $(\mathsf{Ho}(\mathbf{C}))^{\Delta^{[1]}}$  will be called \textbf{a truncated homotopy lift} of $f$ along $g$. Then the set of all such $\ell$ we denote $\mathsf{Lift}_{(\mathsf{Ho}(\mathbf{C}))^{\Delta^{[1]}}}(f;g)$.
\end{definition}
\begin{lemma}\label{accorlem1}
	For arrows \(p:X\to Y\) and \(q:X'\to Y'\) in \(\mathbf C\),
	the assignment
	\[
	[u]=\bigl[(\alpha_u,\beta_u,\delta_u,\sigma_u^q,\sigma_u^p)\bigr]
	\longmapsto \bigl([\alpha_u],[\beta_u]\bigr)
	\]
	defines a map from morphisms \(p\to q\) in
	\(\mathsf{Ho}(\mathbf C^{\Delta^{[1]}})\) to morphisms
	\([p]\to[q]\) in \((\mathsf{Ho}(\mathbf C))^{\Delta^{[1]}}\).
\end{lemma}
\begin{proof}
	The two triangles of \(u\) give
	\[
	[q]\circ[\alpha_u]=[\delta_u]=[\beta_u]\circ[p],
	\]
	so the pair defines a commutative square.
	A right homotopy from \(u\) to \(v\) is represented by a map
	\(\Omega:\Delta^{[2]}\times\Delta^{[1]}\to\mathbf C\)
	whose restrictions to the edges \(01,02,12\) of the first factor
	are \(u,v,\mathsf d_0q\), respectively.
	Restricting \(\Omega\) to the two endpoints of the second factor
	gives homotopies \(\alpha_u\simeq\alpha_v\) and
	\(\beta_u\simeq\beta_v\). Thus the pair depends only on \([u]\).
	The \(2\)-simplex with vertices \((0,0),(1,1),(2,1)\) likewise gives
	\(\delta_u\simeq\delta_v\). The \(3\)-simplices of the prism
	encode the compatibility of these homotopies with the triangles
	of \(u\) and \(v\).
\end{proof}
\begin{prop}
	The assignments \(p\mapsto[p]\) and
	\([u]\mapsto([\alpha_u],[\beta_u])\) define a canonical
	comparison functor
	\[
	\mathfrak F\colon
	\mathsf{Ho}(\mathbf C^{\Delta^{[1]}})
	\longrightarrow
	(\mathsf{Ho}(\mathbf C))^{\Delta^{[1]}}.
	\]
\end{prop}
\begin{proof}
	The two components of \(\mathfrak F([u])\) are the images of
	\([u]\) under the functors induced by evaluation at the endpoints
	of \(\Delta^{[1]}\). These functors preserve identities and composition, and both
	operations in the ordinary arrow category are computed componentwise.
\end{proof}

\begin{prop}\label{evenstrong}
Let us note that the forgetful functor $$\mathfrak{F}: \mathsf{Ho}(\mathbf{C}^{\Delta^{[1]}}) \to (\mathsf{Ho}(\mathbf{C}))^{\Delta^{[1]}} $$

is full and essentially surjective.
\end{prop}

\begin{proof} This statement follows from the $1$-cell and $2$-cell description in both homotopy categories. Let us make a more detailed justification.
Let $f:X_0\to X_1$ and $g:Y_0\to Y_1$ be objects of
$\mathbf C^{\Delta^{[1]}}$. A morphism from $[f]$ to $[g]$
in $(\mathsf{Ho}(\mathbf C))^{\Delta^{[1]}}$ is a pair
$([a],[b])$ satisfying
\[
[g]\circ[a]=[b]\circ[f].
\]
We choose representatives $a:X_0\to Y_0$, $b:X_1\to Y_1$,
and an edge $h:X_0\to Y_1$ representing this common composite.
By the characterization of composition in the homotopy category
of a quasi-category (established due to \ref{compolo}), there exist two $2$-simplices with boundary
edges $(a,g,h)$ and $(f,b,h)$, respectively.
They agree on the diagonal $h$ and therefore glue to a map
\[
\Delta^{[1]}\times\Delta^{[1]}\longrightarrow\mathbf C.
\]
This is an edge from $f$ to $g$ in the arrow quasi-category,
whose homotopy class is sent by $\mathfrak F$ to $([a],[b])$.
Thus $\mathfrak F$ is full.

Finally, we have that every arrow of $\mathsf{Ho}(\mathbf C)$ is represented
by an edge of $\mathbf C$, so $\mathfrak F$ is surjective on
objects, and hence essentially surjective.
\end{proof}

\begin{cor}
Anytime $\ell: A\to B $ is a homotopy lift of $f$ along $g$ in $\mathbf{C}^{\Delta^{[1]}}$, we have $\mathfrak{F}(\ell)$ to be a truncated homotopy lift of $\mathfrak{F}(f)$ along $\mathfrak{F}(g)$.
\end{cor}

\begin{cor}\label{noufrompro}
Any truncated homotopy lift of $f: A\to C$ along $g: B\to C$ in $\mathbf{C}^{\Delta^{[1]}}$ can be seen as a pair $([\ell_0],[\ell_{-1}])$ making this triangular prism

\[
\begin{tikzcd}[row sep=3.5em, column sep=3.5em]
	A_0
	\arrow{rr}{[\ell_{0}]}
	\arrow{dr}[swap]{[f_{0}]}
	\arrow{dd}[swap]{[p_0]}
	&&
	B_0
	\arrow{dl}{[g_{0}]}
	\arrow{dd}{[p_1]}
	\\
	&
	C_0
	\arrow[dd, "{[p_2]}"{pos=.22}]
	&
	\\
	A_{-1}
	\arrow[rr, "{[\ell_{-1}]}"{pos=.78, above}]
	\arrow{dr}[swap]{[f_{-1}]}
	&&
	B_{-1}
	\arrow{dl}[swap]{[g_{-1}]}
	\\
	&
	C_{-1}
	&
\end{tikzcd}
\]

strictly commutative in $\mathsf{Ho}(\mathbf{C})$.

\end{cor}

\begin{rem}
Having  the strict lifting problem (\ref{noufrompro}) we can find a set of all truncated homotopy lifts of $f$ along $g$ (denoted as $\mathsf{fib}(f;g)$) in terms of strict \mbox{($1$-category)} pullback construction. The pullback reads
\[
\begin{tikzcd}
	\mathsf{fib}(f;g) \arrow[r] \arrow[d]
	&
	\mathsf{hom}_{(\mathsf{Ho}(\mathbf{H}))^{\Delta^{[1]}}}([p_0], [p_1]) \arrow[d]
	\\
	* \arrow[r]
	&
	\mathsf{hom}_{(\mathsf{Ho}(\mathbf{H}))^{\Delta^{[1]}}}([p_0], [p_2]) .
\end{tikzcd}
\]

We can also unwind the way how to compute a set of morphisms in a strict arrow category and write a $1$-pullback square

\[
\begin{tikzcd}
	\mathsf{hom}_{\mathsf{Ho}(\mathbf{H})^{\Delta^{[1]}}}([p_0],[p_1]) \arrow[r] \arrow[d]
	&
	\mathsf{hom}_{\mathsf{Ho}(\mathbf{H})}(A_{-1}, B_{-1}) \arrow[d]
	\\
	\mathsf{hom}_{\mathsf{Ho}(\mathbf{H})}(A_{0}, B_{0}) \arrow[r]
	&
	\mathsf{hom}_{\mathsf{Ho}(\mathbf{H})}(A_0,B_{-1}) .
\end{tikzcd}
\]

\end{rem}

Having said this, we can return to our original (truncated) homotopy lifting problem in $\mathbf{H}^{\Delta^{[1]}}$ for a cohesive $\infty$-topos $\mathbf{H}$.

\begin{rem}\label{lamma}
Let us recall what are endpoints (faces) of $1$-cells in $\mathsf{Ho}(\mathbf{H})$ (or alternatively endpoints of $0$-cells in $(\mathsf{Ho}(\mathbf{H}))^{\Delta^{[1]}}$) in the case of higher pair groupoid, higher fundamental groupoid and higher Atiyah groupoid (or to say better their $\mathfrak{F}$ image)

\begin{itemize}
	\item $(\mathfrak{F} \mathbb{P}\mathbbm{air}(M))_0 \simeq M$
	\item $(\mathfrak{F}\mathbb{P}\mathbbm{air}(M) )_{-1}\simeq *,$
	\item $(\mathfrak{F}\mathbb{P}(M))_0 \simeq M,$
	\item $(\mathfrak{F}\mathbb{P}(M))_{-1} \simeq \mathbf{\Pi}(M),$
	\item $(\mathfrak{F}\mathbb{A}\mathbbm{t}(g))_0 \simeq M,$
	\item $(\mathfrak{F}\mathbb{A}\mathbbm{t}(g))_{-1} \simeq \mathsf{coim}_1(g)\, ,$
\end{itemize}

where the subscript $0$ denotes the source and $-1$  the target of a morphism.
\end{rem}

Let us define one concrete lifting triangle which plays the major role in the main statement of this chapter.
\begin{definition}\label{bothdefinedin}
Let us suppose two canonically given morphisms in $(\mathsf{Ho}(\mathbf{H}))^{\Delta^{[1]}}$. First we establish a morphism $$\rho: \mathfrak{F}\mathbb{P}(M) \to \mathfrak{F}\mathbb{P}\mathbbm{air}(M)$$ by specifying $ \rho_0 := \id_M\,,
\rho_{-1} := t\,\footnote{Where $t$ stands for a unique homotopy class of terminal morphisms.}\, , $ and now a morphism

$$\tau: \mathfrak{F}\mathbb{A}\mathbbm{t}(g) \to  \mathfrak{F}\mathbb{P}\mathbbm{air}(M)$$

by specifying $ \tau_0 := \id_M,\, \tau_{-1} := t\, .$

One can easily check that both morphisms are well defined. We will call the following diagram

\label{liftdia-zero}
\[\begin{tikzcd}[column sep=large]
	&  & \mathfrak{F}\mathbb{A}\mathbbm{t}(g) \ar[dd, "\tau" ] \\
	&  & \\
	\mathfrak{F}	\mathbb{P}(M) \ar[rr,""{name=U, below}, "\rho"] & &
	\mathfrak{F}	\mathbb{P}\mathbbm{air}(M)  \\
\end{tikzcd}\]

\underline{the higher truncated Atiyah lifting triangle}.

\end{definition}

\begin{lemma}\label{duelema}
Assume we are given a morphism $ g: M \to \mathbf{B}\mathsf{G}$ in $ \mathsf{Ho}(\mathbf{H})$ and any morphism \mbox{$\sigma: \mathfrak{F}\mathbb{P}(M) \to \mathfrak{F}\mathbb{A}\mathbbm{t}(g)$} in $(\mathsf{Ho}(\mathbf{H}))^{\Delta^{[1]}}$ for which we demand $\sigma_0:M \to M$ to be an identity morphism in $\mathsf{Ho}(\mathbf{H})$.  We claim that $\sigma$ is a lift of a morphism $\rho$  along a morphism $\tau$ (both defined in Definition (\ref{bothdefinedin})).

Pictorially the lifting diagram reads as follows:

\label{liftdia}
\[\begin{tikzcd}[column sep=large]
	&  & \mathfrak{F}\mathbb{A}\mathbbm{t}(g) \ar[dd, "\tau" ] \\
	&  & \\
	\mathfrak{F}\mathbb{P}(M) \ar[rr,""{name=U, below}, "\rho"] \ar[rruu, dashed, "\sigma"]& &
	\mathfrak{F}\mathbb{P}\mathbbm{air}(M)  \\
\end{tikzcd}\]

\end{lemma}

\begin{proof}
Due to Corollary (\ref{noufrompro}) it is a routine strict commutativity check in $\mathsf{Ho}(\mathbf{H})$.
\end{proof}

\begin{cor}\label{koro}
If we are given a morphism $ g: M \to \mathbf{B}\mathsf{G}$ in $\mathsf{Ho}(\mathbf{H})$ and any its mono-epi factorisation $g  =c_g \circ g'$ then we claim that the set of lifts $$\sigma: \mathfrak{F}\mathbb{P}(M) \to \mathfrak{F}\mathbb{A}\mathbbm{t}(g)$$ in $(\mathsf{Ho}(\mathbf{H}))^{\Delta^{[1]}}$ of a morphism $\rho$ along a morphism $\tau$ satisfying the property $\sigma_{0} = \id_M$ bijectively corresponds to the set $$\{s \in	\pi_0 \mathsf{Map}_{\mathbf{H}}(\mathbf{ \Pi}(M), \mathsf{coim}(g))
|\, s \circ i_M = g' \}\, .$$

\end{cor}
\begin{proof}
As we have seen in Lemma (\ref{duelema}), there is no extra condition on $\sigma: \mathfrak{F}\mathbb{P}(M) \to \mathfrak{F} \mathbb{A}\mathbbm{t}(g)$ to be a lift. We know from Corollary (\ref{noufrompro}) that having such a morphism just accounts to having a commutative diagram

\begin{equation*}
	\begin{tikzcd}
		\mathfrak{F}	\mathbb{P}(M)_0\ar[d, twoheadrightarrow]\ar[r, "\sigma_0"]& \mathfrak{F}\mathbb{A}\mathbbm{t}(g)_0\ar[d, twoheadrightarrow]\\
		\mathfrak{F}	\mathbb{P}(M)_{-1}	 \ar[r, "\sigma_{-1}"] &  \mathfrak{F}\mathbb{A}\mathbbm{t}(g)_{-1}
	\end{tikzcd}
\end{equation*}

in $\mathsf{Ho}(\mathbf{H})$. Desired result is immediate when we put $\sigma_0 := \id_M$ and $\sigma_{-1}:=s$.

\end{proof}

\subsection{Distinct role of the section property in the theory of higher connections}

Here is one of the main results.

\begin{theorem} \label{maint}

\textbf{Part I}.	Assume we are given some $g \in \pi_0 \mathsf{Map}_{\mathbf{H}}(M, \mathbf{B}\mathsf{G})$. If $\nabla \in \pi_0 \mathsf{Map}_{\mathbf{H}}(\mathbf{\Pi}(M), \mathbf{B}\mathsf{G})$ is over $g$ then it uniquely determines a morphism $\sigma \in (\mathsf{Ho}(\mathbf{H}))^{\Delta^{[1]}}$ such that $\sigma$ is a lift of the diagram above (\ref{liftdia}) with the property $\sigma_0 = \id_M$.
\\

\textbf{Part II}.	Consider we have  $\mathbb{A}\mathbbm{t}(g)$ which originates from some $g \in \pi_0 \mathsf{Map}_{\mathbf{H}}(M, \mathbf{B}\mathsf{G})$ and have a lift $\sigma: \mathfrak{F}\mathbb{P}(M) \to \mathfrak{F}\mathbb{A}\mathbbm{t}(g)$ (in the diagram \ref{bothdefinedin}) satisfying $\sigma_0 = \id_M$ . If define $\nabla := c_g \circ s$ (where $s$ is given from the bijection discussed in \ref{koro} and \(c_g\) is the structure morphism  of the chosen factorization) then we claim that $\nabla$ is over $g$.
\\

\textbf{Part III}. Constructions described in the previous two parts are mutual set inverses. Hence, there is a bijection between the set of (higher) principal connections over (higher) principal \mbox{$\mathsf{G}$-bundle} given by an element $g \in \pi_0 \mathsf{Map}_{\mathbf{H}}(M, \mathbf{B}\mathsf{G})$ and the set of lifts \mbox{$\sigma: \mathfrak{F}\mathbb{P}(M) \to \mathfrak{F}\mathbb{A}\mathbbm{t}(g)$} of morphism $\rho: \mathfrak{F}\mathbb{P}(M) \to \mathfrak{F} \mathbb{P}\mathbbm{air}(M)$ along a morphism \mbox{$\tau: \mathfrak{F}\mathbb{A}\mathbbm{t}(g) \to  \mathfrak{F}\mathbb{P}\mathbbm{air}(M)$} satisfying $\sigma_0 = \id_M$ in $(\mathsf{Ho}(\mathbf{H}))^{\Delta^{[1]}}$ for the same underlying $g \in \pi_0 \mathsf{Map}_{\mathbf{H}}(M, \mathbf{B}\mathsf{G})$.\footnote{We know from the previous discussion that these lifts come as truncated versions of the full homotopy lifts in $\mathsf{Ho}(\mathbf{H}^{\Delta^{[1]} }_{\mathrm{eff-epi}}) \cong
	\mathsf{Ho}(\mathsf{Grpd}(\mathbf{H}))  $.}
	\end{theorem}

	\begin{proof}
\textbf{Part I.} \rm If $\nabla$ is over $g$ then the diagram

\[\begin{tikzcd}[column sep=large]
	& \mathbf{\Pi}(M) \ar[dr,"\nabla" ] & \\
	M \ar[ur, twoheadrightarrow, "i_M"] \ar[dr,twoheadrightarrow, "g'"'] & &  \mathbf{B}\mathsf{G}  \\
	& \mathsf{coim}_1(g) \ar[ur, hookrightarrow, "\mathsf{c}_g"']  &
\end{tikzcd}\]

commutes from the very definition of $\nabla$ being over $g$. Due to the Lemma \ref{implem} we can define $\sigma_{-1}:= (c_{(\nabla' \circ c_{i_M})})^{-1} \circ \nabla^{\prime}$. We immediately see that $g' = \sigma_{-1} \circ i_M  $ and thus a pair $(\sigma_{-1}, \sigma_0)$ defines (in the sense of Corollary \ref{noufrompro} and Corollary \ref{koro}) a morphism $\sigma: \mathfrak{F}\mathbb{P}(M) \to \mathfrak{F} \mathbb{A}\mathbbm{t}(g)$ in $(\mathsf{Ho}(\mathbf{H}))^{\Delta^{[1]}}$ which is (due to the Lemma \ref{duelema}) a lift of a morphism $\rho: \mathfrak{F}\mathbb{P}(M) \to \mathfrak{F}\mathbb{P}\mathbbm{air}(M)$ along a morphism $\tau: \mathfrak{F}\mathbb{A}\mathbbm{t}(g) \to  \mathfrak{F}\mathbb{P}\mathbbm{air}(M)$.
\\

\textbf{Part II.} Here we need to prove that the rectangle

\[\begin{tikzcd}[column sep=large]
	& \mathbf{\Pi}(M) \ar[dr,"\nabla" ] \ar[dd, "s"]& \\
	M \ar[ur, twoheadrightarrow, "i_M"] \ar[dr,twoheadrightarrow, "g'"'] & &  \mathbf{B}\mathsf{G}  \\
	& \mathsf{coim}_1(g) \ar[ur, hookrightarrow, "\mathsf{c}_g"']  &
\end{tikzcd}\]

commutes. But it is true because the right triangle commutes from the assumption and the left triangle commutes directly from the property of $s$ stated in Corollary (\ref{koro}).
\\

\textbf{Part III.} To show this part it suffices to compose steps made in Part I and Part II in both orders. This leaves us with checking these two identities

\begin{itemize}
	\item ($\mathrm{I} \to \mathrm{II} \to \mathrm{I}$): $$\nabla = c_{g} \circ c_{\nabla^{\prime} \circ c_{\iota_M}}^{-1} \circ \nabla^{\prime}\, ,$$

	\item ($ \mathrm{II} \to \mathrm{I} \to  \mathrm{II}$): $$ \sigma_{-1} = c_{(c_g\circ \sigma_{-1})^{\prime}  \circ c_{\iota_M}}^{-1}\circ (c_g \circ \sigma_{-1})^{\prime}\, .$$

\end{itemize}

 Since $i_M$ and $\nabla'$ are effective epimorphisms,
their composite is an effective epimorphism. Consequently,
\[
g=c_{\nabla}\circ(\nabla'\circ i_M)
\]
is another effective epimorphism--monomorphism factorisation
of $g$. By uniqueness of such factorisations
(Corollary~\ref{unikfak}), there is a comparison isomorphism
\[
\kappa_{\nabla}:\mathsf{coim}_1(g)
\xrightarrow{\cong}\mathsf{coim}_1(\nabla)
\]
satisfying
\begin{equation}\label{part-iii-comparison-identities}
	\kappa_{\nabla}\circ g'=\nabla'\circ i_M,
	\qquad
	c_{\nabla}\circ\kappa_{\nabla}=c_g.
\end{equation}
Under the canonical identifications in the factorisation
diagram~\eqref{eq:factorisation-diagram}, this is precisely the
morphism
\[
\kappa_{\nabla}=c_{(\nabla'\circ c_{i_M})}
\]
appearing in Lemma~\ref{implem} and in Part I.

Starting with $\nabla$, Part I assigns the lift whose
components are
\[
\sigma_0=\id_M,
\qquad
\sigma_{-1}=\kappa_{\nabla}^{-1}\circ\nabla'.
\]
Applying Part II to this lift gives
\[
\begin{aligned}
	c_g\circ\sigma_{-1}
	&=c_g\circ\kappa_{\nabla}^{-1}\circ\nabla'\\
	&=c_{\nabla}\circ\kappa_{\nabla}
	\circ\kappa_{\nabla}^{-1}\circ\nabla'\\
	&=c_{\nabla}\circ\nabla'
	=\nabla.
\end{aligned}
\]
Thus the connection is recovered, proving the first identity
\[
\nabla
=c_g\circ c_{(\nabla'\circ c_{i_M})}^{-1}\circ\nabla'.
\]

Conversely, start with a lift $\sigma$ and put
$s:=\sigma_{-1}$. By Corollary~\ref{koro},
$s\circ i_M=g'$. Part II therefore defines a connection
\[
\nabla_s:=c_g\circ s,
\qquad
\nabla_s\circ i_M=g.
\]
Applying Part I to $\nabla_s$ produces a lift with zeroth
component $\id_M$ and lower component
\[
s^{\mathrm{new}}
:=\kappa_{\nabla_s}^{-1}\circ\nabla_s'.
\]
The computation above, applied to $\nabla_s$, gives
\[
c_g\circ s^{\mathrm{new}}
=\nabla_s
=c_g\circ s.
\]
We may cancel $c_g$ in $\mathsf{Ho}(\mathbf{H})$.
Indeed, since $c_g$ is represented by a monomorphism in
$\mathbf{H}$, postcomposition induces a $(-1)$-truncated
map of spaces
\[
\mathsf{Map}_{\mathbf{H}}
\bigl(Z,\mathsf{coim}_1(g)\bigr)
\longrightarrow
\mathsf{Map}_{\mathbf{H}}
\bigl(Z,\mathbf{B}\mathsf{G}\bigr)
\]
for every object $Z$. Such a map is injective on connected
components. Taking $Z=\mathbf{\Pi}(M)$ therefore yields
$s^{\mathrm{new}}=s$. In the original notation, this is
exactly the second identity
\[
\sigma_{-1}
=c_{\bigl((c_g\circ\sigma_{-1})'\circ c_{i_M}\bigr)}^{-1}
\circ(c_g\circ\sigma_{-1})'.
\]
The zeroth component is also unchanged. Since a morphism
in the ordinary arrow category
$(\mathsf{Ho}(\mathbf{H}))^{\Delta^{[1]}}$ is determined by
its two components, the original lift $\sigma$ is recovered.
Hence the constructions in Parts I and II are mutually
inverse, establishing the asserted bijection.

Finally, the same cancellation argument shows that the
homotopy class $s$ satisfying $c_g\circ s=\nabla$ is unique
whenever it exists. Thus the construction in Part I is
independent of the auxiliary factorisation of $\nabla$,
with the chosen factorisation of $g$ held fixed.
\end{proof}

 There is a way how one can generalize this programme connecting the truncated homotopy lifts with connected components of mapping space $\mathsf{Map}_{\mathbf{H}}(M,\flat \mathbf{B}\mathsf{G})$ leading into the full $\infty$-category comparison between spaces (Kan simplicial sets) of lifts in a "full" Atiyah triangle
\[\begin{tikzcd}[column sep=large]
&  & \mathbb{A}\mathbbm{t}(g) \ar[dd, "\tau" ] \\
&  & \\
\mathbb{P}(M) \ar[rr,""{name=U, below}, "\rho"] \ar[rruu, dashed, "\sigma"]& &
\mathbb{P}\mathbbm{air}(M)  \\
\end{tikzcd}\]

in $\mathsf{Grpd}(\mathbf{H})$ with data (which can be interpreted as higher gauge transformations of all orders) encapsulated in spaces $\mathsf{Map}_{\mathbf{H}}(M,\flat \mathbf{B}\mathsf{G})$. So, let us discuss the generalization of this set-theoretical correspondence onto a correspondence between spaces.

\section{Higher coherent lifts}

Throughout this chapter, we still denote $M$ a non-empty smooth
finite-dimensional manifold, regarded as a $0$-truncated object of
$\mathbf{H}$. However, in order to distinguish between $1$-cells in $\mathbf{H}$ and morphisms in $\mathsf{Ho}(\mathbf{H})$ we keep the symbol $f \in \mathbf{H}_1$ for an $1$-cell in $\mathbf{H}$ and $[f] \in \mathsf{Ho}(\mathbf{H})$ for a morphism in its homotopy $1$-category. Within this notation we choose a representative
$g:M\to\mathbf{B}\mathsf{G}$ of the classifying morphism considered
above, together with an effective epimorphism--monomorphism
factorisation
\[
M\xrightarrow{\ g'\ }\mathsf{coim}_1(g)
\xrightarrow{\ c_g\ }\mathbf{B}\mathsf{G}
\]
and a $2$-cell $\vartheta_g:c_g\circ g'\simeq g$ in
$\mathsf{Map}_{\mathbf{H}}(M,\mathbf{B}\mathsf{G})$. We keep this
factorisation and $2$-cell fixed.\footnote{Strictly speaking $\vartheta_g$ is $1$-cell of the mapping space, but it can be also seen as a $2$-cell in $\mathbf{H}$.} We also keep $i_M:M\to\mathbf{\Pi}(M)$ for the
unit of the shape--discrete adjunction. This is an effective epimorphism
by Lemma~\ref{effepi}. Homotopy fibres and homotopy pullbacks of these mapping spaces
are taken in the category of spaces (Kan simplicial sets in our model).

\subsection{The space of coherent lifts}

Choose a terminal map $t_M:M\to *$. Any point of $M$ gives a section
of $t_M$, so $t_M$ is an effective epimorphism. Under the equivalence
$\mathsf{U}$ of Proposition~\ref{rimark}, $\mathbb{P}(M)$,
$\mathbb{A}\mathbbm{t}(g)$ and $\mathbb{P}\mathbbm{air}(M)$ correspond
respectively to $i_M$, $g'$ and $t_M$. We use this equivalence to choose
morphisms
\[
\hat{\rho}:\mathbb{P}(M)\longrightarrow\mathbb{P}\mathbbm{air}(M),
\qquad
\hat{\tau}:\mathbb{A}\mathbbm{t}(g)
\longrightarrow\mathbb{P}\mathbbm{air}(M)
\]
with upper horizontal map $\id_M$ in the corresponding arrow diagrams.
In the simplicial presentation of Definition~\ref{foldefpurpos},
these diagrams can be represented by the quintuples
\[
\bigl(\id_M,t_1,t_2,
\sigma_{\hat{\rho}}^{t_M},\sigma_{\hat{\rho}}^{i_M}\bigr),
\qquad
\bigl(\id_M,\tilde{t}_1,\tilde{t}_2,
\sigma_{\hat{\tau}}^{t_M},\sigma_{\hat{\tau}}^{g'}\bigr),
\]
where
\[
t_1:\mathbf{\Pi}(M)\to *,\qquad
\tilde{t}_1:\mathsf{coim}_1(g)\to *,\qquad
t_2,\tilde{t}_2:M\to *,
\]
and the faces of the two $2$-simplices in each square are as in that
definition.

As one can check briefly, if $a:A_0\to A_{-1}$ is an effective epimorphism,
evaluation at the source induces an equivalence
\[
\mathsf{Map}_{\mathbf{H}^{\Delta^{[1]}}_{\mathrm{eff-epi}}}
(a,t_M)
\simeq
\mathsf{Map}_{\mathbf{H}}(A_0,M).
\]
In the arrow mapping-space formula, both mapping spaces into $*$
are contractible. Source evaluation is natural in $a$, and its
homotopy fibre over any specified upper horizontal map is
contractible. Applying this to $\id_M$ justifies both choices.
The arrows of Definition~\ref{bothdefinedin} are
$\rho=\mathfrak{F}([\mathsf{U}(\hat{\rho})])$ and
$\tau=\mathfrak{F}([\mathsf{U}(\hat{\tau})])$.

\begin{definition}
	The \underline{space of coherent lifts} of $\hat{\rho}$ along
	$\hat{\tau}$ is
	\begin{equation}\label{coherent-lift-groupoid}
		\mathcal{L}_g
		:=
		\mathsf{Map}_{
			\mathsf{Grpd}(\mathbf{H})_{/\mathbb{P}\mathbbm{air}(M)}}
		\bigl(\hat{\rho},\hat{\tau}\bigr).
	\end{equation}
	Here the slice is formed in the $(\infty,1)$-category
	$\mathsf{Grpd}(\mathbf{H})$, before passing to a homotopy category.
\end{definition}

A point ($0$-cell) $F$ of $\mathcal{L}_g$ consists of a morphism
$u_F:\mathbb{P}(M)\to\mathbb{A}\mathbbm{t}(g)$ together with
a specified homotopy
\[
\lambda_F:\hat{\tau}\circ u_F\simeq\hat{\rho}.
\]
Under Proposition~\ref{rimark}, the morphism $u_F$ is represented
by a homotopy coherent square
\[
\begin{tikzcd}[column sep=large,row sep=large]
	M \arrow[r,"\alpha_F"] \arrow[d,"i_M"']
	& M \arrow[d,"g'"] \\
	\mathbf{\Pi}(M) \arrow[r,"\beta_F"']
	& \mathsf{coim}_1(g),
\end{tikzcd}
\]
with a specified homotopy
\[
h_F:g'\circ\alpha_F\simeq\beta_F\circ i_M.
\]
In the simplicial presentation of Definition~\ref{foldefpurpos},
a representative of this square is the quintuple
\[
\bigl(\alpha_F,\beta_F,\delta_F,
\sigma_F^{g'},\sigma_F^{i_M}\bigr),
\]
where $\delta_F:M\to\mathsf{coim}_1(g)$ is its diagonal edge and
\[
\begin{aligned}
	\mathsf{f}_2\sigma_F^{g'}&=\alpha_F,
	&\mathsf{f}_0\sigma_F^{g'}&=g',
	&\mathsf{f}_1\sigma_F^{g'}&=\delta_F,\\
	\mathsf{f}_2\sigma_F^{i_M}&=i_M,
	&\mathsf{f}_0\sigma_F^{i_M}&=\beta_F,
	&\mathsf{f}_1\sigma_F^{i_M}&=\delta_F.
\end{aligned}
\]
The two triangles express both composites through $\delta_F$.
They encode $h_F$ after choosing composites. The additional $2$-cell
$\lambda_F$ belongs to the slice datum.

Evaluating $\lambda_F$ at the source supplies a specified homotopy
\[
a_F:\alpha_F\simeq\id_M.
\]
Thus we have $[\alpha_F]=[\id_M]$ in $\mathsf{Ho}(\mathbf{H})$.

\begin{prop}\label{coherent-lifts-fibre-model}
	There is an equivalence of spaces
	\begin{equation}\label{coherent-lifts-as-fibre}
		\mathcal{L}_g\simeq
		\mathsf{hofib}_{g'}\left(
		\mathsf{Map}_{\mathbf{H}}
		\bigl(\mathbf{\Pi}(M),\mathsf{coim}_1(g)\bigr)
		\xrightarrow{\ i_M^*\ }
		\mathsf{Map}_{\mathbf{H}}
		\bigl(M,\mathsf{coim}_1(g)\bigr)
		\right).
	\end{equation}
\end{prop}

\begin{proof}
	The effective epimorphisms form a full subcategory of the arrow
	category. Its mapping-space formula therefore gives
	\[
	\begin{aligned}
		&\mathsf{Map}_{\mathbf{H}^{\Delta^{[1]}}_{\mathrm{eff-epi}}}
		(i_M,g')\\
		&\qquad\simeq
		\mathsf{Map}_{\mathbf{H}}(M,M)
		\mathop{\times}\limits^{h}_{
			\mathsf{Map}_{\mathbf{H}}(M,\mathsf{coim}_1(g))}
		\mathsf{Map}_{\mathbf{H}}
		\bigl(\mathbf{\Pi}(M),\mathsf{coim}_1(g)\bigr).
	\end{aligned}
	\]
	The two maps to the base are postcomposition with $g'$ and
	precomposition with $i_M$. The slice mapping space
	$\mathcal{L}_g$ is the homotopy fibre of postcomposition with
	$\hat{\tau}$ over $\hat{\rho}$. Under source evaluation on maps
	into $t_M$, postcomposition corresponds to the first projection
	in this pullback, since the upper horizontal map of $\hat{\tau}$
	is $\id_M$. Under evaluation at the source, the $0$-cell $\hat{\rho}$ is sent
	to the $0$-cell $\id_M$ of $\mathsf{Map}_{\mathbf H}(M,M)$.
	Thus $\mathcal L_g$ is the homotopy pullback of the first projection
	in the preceding display along the simplicial map
	\[
	\Delta^{[0]} \xrightarrow{\ \id_M\ } \mathsf{Map}_{\mathbf H}(M,M)
	\]
	selecting $\id_M$. Postcomposition with $g'$ sends $\id_M$ to $g'$.
	Hence, by pasting homotopy pullback squares, $\mathcal L_g$ is
	equivalent to the homotopy pullback of $i_M^*$ along the simplicial
	map
	\[
	\Delta^{[0]} \xrightarrow{\ g'\ }
	\mathsf{Map}_{\mathbf H}\bigl(M,\mathsf{coim}_1(g)\bigr)
	\]
	selecting $g'$. This gives~\eqref{coherent-lifts-as-fibre}.

	In order to write it more explicitly, let us take $F$ a $0$-cell of $\mathcal L_g$ and write
for simplicity	$Y:=\mathsf{Map}_{\mathbf H}(M,\mathsf{coim}_1(g))$, represented	by a Kan complex. The coherent square defining $u_F$ supplies the
	$1$-cell $h_F$, and postcomposition of $a_F$ with $g'$ supplies
	the $1$-cell $(g')_*(a_F)$. Their sources and targets are
	\[
	h_F:g'\circ\alpha_F\longrightarrow\beta_F\circ i_M,
	\qquad
	(g')_*(a_F):g'\circ\alpha_F\longrightarrow g'.
	\]
	These two $1$-cells have the same source. By the Kan condition,
	there is a $2$-cell $\sigma_F$ of $Y$ with
	\[
	\mathsf f_2\sigma_F=h_F,
	\qquad
	\mathsf f_1\sigma_F=(g')_*(a_F).
	\]
	Its remaining face is a $1$-cell
	\[
	H_F:=\mathsf f_0\sigma_F:\beta_F\circ i_M\longrightarrow g'.
	\]
	Under~\eqref{coherent-lifts-as-fibre}, the image of $F$ is
	represented by the $0$-cell $(\beta_F,H_F)$ of the homotopy fibre.
	The three faces of $\sigma_F$ give the equality
	\[
	[H_F]=[(g')_*(a_F)]\circ[h_F]^{-1}
	\qquad\text{in }\mathsf{Ho}(Y).
	\]
	This description is induced by an equivalence of homotopy pullbacks,
	so it also identifies $2$-cells and higher ones.
\end{proof}

The target of postcomposition with $\hat{\tau}$ is
\[
\mathsf{Map}_{\mathsf{Grpd}(\mathbf{H})}
\bigl(\mathbb{P}(M),\mathbb{P}\mathbbm{air}(M)\bigr)
\simeq\mathsf{Map}_{\mathbf{H}}(M,M).
\]
Since $M$ is $0$-truncated, the external mapping space
$\mathsf{Map}_{\mathbf H}(M,M)$ is $0$-truncated as well.
Hence, for a fixed $u_F$, the space of homotopies
$\lambda_F:\hat{\tau}\circ u_F\simeq\hat{\rho}$ is contractible
whenever $[\hat{\tau}]\circ[u_F]=[\hat{\rho}]$, and is empty
otherwise. Thus forgetting $\lambda_F$ induces the following
bijection on connected components. Consequently
taking the homotopy fibre over $\hat{\rho}$ and then $\pi_0$ gives
the ordinary fibre on components. In particular,
\[
\pi_0(\mathcal{L}_g)\cong
\mathsf{hom}_{
	\mathsf{Ho}(\mathsf{Grpd}(\mathbf{H}))_{/\mathbb{P}\mathbbm{air}(M)}}
\bigl([\hat{\rho}],[\hat{\tau}]\bigr).
\]
Via Proposition~\ref{rimark}, the right-hand side is the set of
homotopy lifts in the sense of Definition~\ref{homolift}.
The bijection forgets $\lambda_F$ and retains the class of the entire
coherent square $u_F$.

\subsection{Passage to truncated homotopy lift data}

Let us denote
\[
T_g:=
\mathsf{Lift}_{(\mathsf{Ho}(\mathbf{H}))^{\Delta^{[1]}}}
(\rho;\tau).
\]
By Definition~\ref{bothdefinedin} and Corollary~\ref{koro},
this set identifies with
\[
\left\{
\bigl([\id_M],[\beta]\bigr)\ \middle|\
\begin{gathered}
	\relax[\beta]\in\mathsf{hom}_{\mathsf{Ho}(\mathbf{H})}
	\bigl(\mathbf{\Pi}(M),\mathsf{coim}_1(g)\bigr),\\
	[\beta]\circ[i_M]=[g']
\end{gathered}
\right\}.
\]
Applying $\mathfrak{F}$ to $[\mathsf{U}(u_F)]$ gives
\[
q:\pi_0(\mathcal{L}_g)\longrightarrow T_g,
\qquad
q([F]):=\bigl([\alpha_F],[\beta_F]\bigr)
=\bigl([\id_M],[\beta_F]\bigr).
\]
In the fibre model~\eqref{coherent-lifts-as-fibre}, $q$ sends
$[(\beta,H)]$ to $([\id_M],[\beta])$. In particular it forgets
the choice of the $2$-cell $H:\beta\circ i_M\simeq g'$. Every element of
$T_g$ admits such a representative because
$[\beta]\circ[i_M]=[g']$ is precisely the existence of such a $2$-cell.
Thus we conclude that $q$ is surjective.

There is an exact criterion for injectivity. Let us simplify notation and write again
\[
X:=\mathsf{Map}_{\mathbf H}
\bigl(\mathbf{\Pi}(M),\mathsf{coim}_1(g)\bigr),
\qquad
Y:=\mathsf{Map}_{\mathbf H}
\bigl(M,\mathsf{coim}_1(g)\bigr),
\]
and represent $i_M^*:X\to Y$ by a map of Kan complexes. We use the
simplicial model $X\times_Y Y_{/g'}$ for $\mathcal L_g$. Its $0$-cells
are pairs $(\beta,H)$, where $\beta$ is a $0$-cell of $X$ and
$H:\beta\circ i_M\to g'$ is a $1$-cell of $Y$. The map $q$ sends
the homotopy class $[(\beta,H)]$ to $([\id_M],[\beta])$. Let us emphasis that we compose morphisms in the
homotopy category from right to left.

Fix $([\id_M],[\beta])\in T_g$ and choose a representative $\beta$.
Every element of the fibre of $q$ over $([\id_M],[\beta])$ has a
representative whose first entry is this particular $\beta$. Indeed,
let $(\widetilde\beta,\widetilde H)$ represent an element of the fibre.
Since $[\widetilde\beta]=[\beta]$ and $X$ is a Kan complex, there is a
$1$-cell $a:\beta\to\widetilde\beta$ in $X$. The Kan condition in $Y$
gives a $2$-cell $\sigma$ with
\[
\mathsf f_2\sigma=i_M^*(a),
\qquad
\mathsf f_0\sigma=\widetilde H.
\]
Its remaining face $H_0:=\mathsf f_1\sigma$ is a $1$-cell
$\beta\circ i_M\to g'$. By the definition of $Y_{/g'}$, the pair
$(a,\sigma)$ is a $1$-cell from $(\beta,H_0)$ to
$(\widetilde\beta,\widetilde H)$ in $X\times_Y Y_{/g'}$. Thus we have
$[(\beta,H_0)]=[(\widetilde\beta,\widetilde H)]$.

Now let $H_0,H_1:\beta\circ i_M\to g'$ be $1$-cells of $Y$.
Since $X\times_Y Y_{/g'}$ is a Kan complex, the two $0$-cells
$(\beta,H_0)$ and $(\beta,H_1)$ represent the same element of
$\pi_0(\mathcal L_g)$ if and only if there is a $1$-cell from the
first to the second. Such a $1$-cell consists of a $1$-cell
$b:\beta\to\beta$ in $X$ and a $2$-cell $\tau$ in $Y$ with
\[
\mathsf f_2\tau=i_M^*(b),\qquad
\mathsf f_0\tau=H_1,\qquad
\mathsf f_1\tau=H_0.
\]
Equivalently, $[(\beta,H_0)]=[(\beta,H_1)]$ if and only if there is
a $1$-cell $b:\beta\to\beta$ in $X$ such that
\[
[H_0]=[H_1]\circ[i_M^*(b)]
\qquad\text{in }\mathsf{Ho}(Y).
\]

The group $\pi_1(Y,g')=\mathsf{Aut}_{\mathsf{Ho}(Y)}(g')$ acts on
this fibre by postcomposition. Explicitly, for
$\alpha\in\pi_1(Y,g')$, set
\[
\alpha\cdot[(\beta,H)]:=[(\beta,K)],
\qquad [K]:=\alpha\circ[H]\quad\text{in }\mathsf{Ho}(Y).
\]
This is well defined because postcomposition with $\alpha$ preserves
the equality $[H_0]=[H_1]\circ[i_M^*(b)]$ above. The action is
transitive since $\alpha=[H_1]\circ[H_0]^{-1}$ sends
$[(\beta,H_0)]$ to $[(\beta,H_1)]$.

Finally, we fix a $1$-cell $H:\beta\circ i_M\to g'$. By the same
criterion, $\alpha$ fixes $[(\beta,H)]$ if and only if
\[
\alpha\circ[H]=[H]\circ[i_M^*(b)]
\]
for some $1$-cell $b:\beta\to\beta$ in $X$. Hence its stabiliser is
\[
\operatorname{Stab}\bigl([(\beta,H)]\bigr)
=
\bigl\{\,
[H]\circ[i_M^*(b)]\circ[H]^{-1}
\ \big|\ [b]\in\pi_1(X,\beta)
\,\bigr\}
\subseteq \pi_1(Y,g').
\]
Since the action is transitive, this fibre is a singleton if and only
if the stabiliser is all of $\pi_1(Y,g')$. Conjugation by $[H]$ is
an isomorphism from $\pi_1(Y,\beta\circ i_M)$ to $\pi_1(Y,g')$.
Consequently, $q$ is injective if and only if, for every
$([\id_M],[\beta])\in T_g$, the homomorphism
\[
(i_M^*)_*:\pi_1(X,\beta)\longrightarrow\pi_1(Y,\beta\circ i_M)
\]
is surjective. The calculation below (Example \ref{calcbelo}) exhibits a failure of this
condition for an ordinary Lie group.

\subsection{Flat connections on the fixed principal bundle}

\begin{definition}
	The space of flat connections with a specified identification
	of the underlying bundle with the bundle represented by $g$ is
	\begin{equation}\label{fixed-flat-connection-space}
		\mathsf{Conn}_{\mathrm{flat}}(g)
		:=
		\mathsf{hofib}_{g}\left(
		\mathsf{Map}_{\mathbf{H}}
		\bigl(\mathbf{\Pi}(M),\mathbf{B}\mathsf{G}\bigr)
		\xrightarrow{\ i_M^*\ }
		\mathsf{Map}_{\mathbf{H}}
		\bigl(M,\mathbf{B}\mathsf{G}\bigr)
		\right).
	\end{equation}
\end{definition}

A point is a pair $(\nabla,\varepsilon)$ consisting of
\[
\nabla:\mathbf{\Pi}(M)\longrightarrow\mathbf{B}\mathsf{G},
\qquad
\varepsilon:\nabla\circ i_M\simeq g.
\]
Morphisms and higher homotopies in this space respect the
specified identification $\varepsilon$ coherently. Let us recall that the cohesive adjunction $\mathbf{\Pi}\dashv\flat$ gives an
equivalence
\[
\mathsf{Map}_{\mathbf{H}}
\bigl(\mathbf{\Pi}(M),\mathbf{B}\mathsf{G}\bigr)
\simeq
\mathsf{Map}_{\mathbf{H}}
\bigl(M,\flat\mathbf{B}\mathsf{G}\bigr).
\]
Let $\widetilde{\nabla}$ correspond to $\nabla$ under this
equivalence. With $\eta_{\mathbf{B}\mathsf{G}}$ denoting the counit
$\flat\mathbf{B}\mathsf{G}\to\mathbf{B}\mathsf{G}$, the unit--counit
identities give
\[
\eta_{\mathbf{B}\mathsf{G}}\circ\widetilde{\nabla}
\simeq \nabla\circ i_M .
\]
Naturality in $\nabla$ identifies the two forgetful maps up to
homotopy and hence identifies their homotopy fibres over $g$. Thus
$\pi_0\mathsf{Map}_{\mathbf{H}}(M,\flat\mathbf{B}\mathsf{G})$
classifies flat bundles up to equivalence with varying underlying
bundle. The set $\pi_0\mathsf{Conn}_{\mathrm{flat}}(g)$ classifies
flat structures together with their specified identification with $g$,
up to equivalence respecting that identification.

A coherent lift determines
\[
\nabla_F:=c_g\circ\beta_F:
\mathbf{\Pi}(M)\longrightarrow\mathbf{B}\mathsf{G}
\]
and the homotopy
\[
\varepsilon_F:\nabla_F\circ i_M
\xrightarrow{\ c_g\circ H_F\ }c_g\circ g'
\xrightarrow{\ \vartheta_g\ }g.
\]
In the model~\eqref{coherent-lifts-as-fibre}, postcomposition with
$c_g$ commutes coherently with restriction along $i_M$. Functoriality
of homotopy fibres, followed by transport from $c_g\circ g'$ to $g$ along
$\vartheta_g$, gives a map of spaces
\[
c:\mathcal{L}_g\longrightarrow\mathsf{Conn}_{\mathrm{flat}}(g),
\qquad
F\longmapsto(\nabla_F,\varepsilon_F).
\]

\subsection{Comparison with the set-level classification}

To relate this construction to Theorem~\ref{maint}, it is
necessary to distinguish the homotopy fibre in
\eqref{fixed-flat-connection-space} from the ordinary fibre
after taking connected components. Write
\[
S_g:=\left\{
[\nabla]\in\pi_0\mathsf{Map}_{\mathbf{H}}
\bigl(\mathbf{\Pi}(M),\mathbf{B}\mathsf{G}\bigr)
\ \middle|\ [\nabla]\circ[i_M]=[g]
\right\}.
\]
The classification in Theorem~\ref{maint} concerns the
bijection
\[
\Theta_0:T_g\xrightarrow{\cong}S_g,
\qquad
\Theta_0\bigl([\id_M],[\beta]\bigr):=[c_g\circ\beta].
\]
There is also a surjection
\[
r:\pi_0\mathsf{Conn}_{\mathrm{flat}}(g)\longrightarrow S_g,
\qquad
[(\nabla,\varepsilon)]\longmapsto[\nabla],
\]
which forgets the specified identification $\varepsilon$.
Surjectivity follows because $[\nabla \circ i_M]=[g]$ ensures the
existence of a homotopy $\varepsilon:\nabla\circ i_M\simeq g$.
Both composites below send $[(\beta,H)]$ to $[c_g\circ \beta]$, so
\begin{equation}\label{coherent-truncated-comparison}
	r\circ\pi_0(c)=\Theta_0\circ q.
\end{equation}

A further question is whether there is a bijection
$\Theta:T_g\to\pi_0\mathsf{Conn}_{\mathrm{flat}}(g)$ satisfying
$\Theta\circ q=\pi_0(c)$. Theorem~\ref{maint} supplies $\Theta_0$
with target $S_g$. To decide the question about $\Theta$, we first
identify $c$ on the level of spaces.

\subsection{The space-level comparison}

The main theorem of this chapter.
\begin{thm}\label{coherent-flat-comparison}
	The map
	\[
	c:\mathcal{L}_g\longrightarrow\mathsf{Conn}_{\mathrm{flat}}(g)
	\]
	is an equivalence of spaces.
\end{thm}

\begin{proof}
	The effective epimorphism $i_M$ is left orthogonal to the
	monomorphism $c_g$. In the mapping-space formulation of
	orthogonality (see \cite[Definition~5.2.8.1, Remark~5.2.8.2 and
	Example~5.2.8.16]{Lurie:0608040}), this says precisely that the
	following square is a homotopy pullback.
	\[
	\begin{tikzcd}[column sep=large,row sep=large]
		\mathsf{Map}_{\mathbf{H}}
		\bigl(\mathbf{\Pi}(M),\mathsf{coim}_1(g)\bigr)
		\arrow[r,"i_M^*"] \arrow[d,"(c_g)_*"']
		&
		\mathsf{Map}_{\mathbf{H}}
		\bigl(M,\mathsf{coim}_1(g)\bigr)
		\arrow[d,"(c_g)_*"] \\
		\mathsf{Map}_{\mathbf{H}}
		\bigl(\mathbf{\Pi}(M),\mathbf{B}\mathsf{G}\bigr)
		\arrow[r,"i_M^*"']
		&
		\mathsf{Map}_{\mathbf{H}}
		\bigl(M,\mathbf{B}\mathsf{G}\bigr).
	\end{tikzcd}
	\]
	Base change along the point $g'$ in the upper right corner identifies
	the homotopy fibre of the upper horizontal map over $g'$ with that
	of the lower horizontal map over $c_g\circ g'$. Transport along
	$\vartheta_g$ changes the latter basepoint to $g$. By
	\eqref{coherent-lifts-as-fibre} and~\eqref{fixed-flat-connection-space},
	the resulting equivalence is precisely $c$.

	In more explicit terms, a point $(\nabla,\varepsilon)$ determines the
	homotopy coherent square
	\[
	\begin{tikzcd}[column sep=large,row sep=large]
		M \arrow[r,"g'"] \arrow[d,"i_M"']
		& \mathsf{coim}_1(g) \arrow[d,"c_g"] \\
		\mathbf{\Pi}(M) \arrow[r,"\nabla"']
		\arrow[ur,dashed,"\beta"]
		& \mathbf{B}\mathsf{G},
	\end{tikzcd}
	\]
	whose boundary homotopy is
	$\nabla \circ i_M\xrightarrow{\varepsilon}g
	\xrightarrow{\vartheta_g^{-1}}c_g \circ g'$.
	Its space of diagonal fillers consists of morphisms
	$\beta:\mathbf{\Pi}(M)\to\mathsf{coim}_1(g)$,
	homotopies
	\[
	H:\beta\circ i_M\simeq g',
	\qquad
	K:c_g\circ \beta\simeq\nabla,
	\]
	and a homotopy between the two paths from $c_g\circ \beta \circ i_M$ to $g$,
	relative to their endpoints,
	\[
	\vartheta_g\circ(c_g\circ H)\ \simeq\ \varepsilon\circ(K\circ i_M).
	\]
	The space of such data, including all higher homotopies, is the
	homotopy fibre of $c$ over $(\nabla,\varepsilon)$. Orthogonality
	says that this space is contractible.
\end{proof}

\begin{rem}
	The preceding proof also justifies the bijection $\Theta_0$
	directly. Surjectivity follows by choosing a homotopy
	$\nabla  \circ i_M\simeq g$ and applying orthogonality.
	Injectivity follows because the monomorphism $c_g$ induces
	a monomorphism of mapping spaces
	\[
	\mathsf{Map}_{\mathbf{H}}
	\bigl(\mathbf{\Pi}(M),\mathsf{coim}_1(g)\bigr)
	\longrightarrow
	\mathsf{Map}_{\mathbf{H}}
	\bigl(\mathbf{\Pi}(M),\mathbf{B}\mathsf{G}\bigr),
	\]
	and hence an injection on connected components.
	Consequently, \eqref{coherent-truncated-comparison} takes the
	form of a commutative diagram of sets
	\[
	\begin{tikzcd}[column sep=large,row sep=large]
		\pi_0(\mathcal{L}_g)
		\arrow[r,"\pi_0(c)","\cong"'] \arrow[d,"q"']
		& \pi_0\mathsf{Conn}_{\mathrm{flat}}(g) \arrow[d,"r"] \\
		T_g \arrow[r,"\Theta_0","\cong"'] & S_g.
	\end{tikzcd}
	\]
	The compatible bijection $\Theta$ discussed above exists if
	and only if $q$ is bijective, equivalently if and only if
	$r$ is bijective. When this additional condition holds, it
	is necessarily
	\[
	\Theta=\pi_0(c)\circ q^{-1}=r^{-1}\circ\Theta_0.
	\]
\end{rem}

In this short example we will show that injectivity of $q$ might fail even in the case of ordinary principal $\mathsf{G}$-bundle.

\begin{exam}[Non-injectivity of $q$]\label{calcbelo}
Let us work in the $\infty$-topos $\mathbf{H}$, with $M=\mathbb{R}$,
$\mathsf{G}=U(1)$ and $g$ a classifying morphism for the trivial principal bundle. Since
$\mathbf{\Pi}(\mathbb{R})\simeq *$, all flat bundles on $\mathbb{R}$
represent the same class. In particular, $S_g$ and $T_g$ are
singletons. To compute the identified structures, observe that every
smooth $U(1)$-bundle over $\mathbb{R}$ is trivial. Its automorphism
group, in a trivialisation, is $C^\infty(\mathbb{R},U(1))$. The
automorphisms over $*$ form $U(1)$. Thus the restriction in
\eqref{fixed-flat-connection-space} is represented by the inclusion
of one-object groupoids induced by
\[
U(1)\ \longrightarrow\ C^\infty(\mathbb{R},U(1)),
\qquad z\longmapsto(x\longmapsto z).
\]
Here the groupoids compute external mapping spaces. Their
automorphism groups are taken as ordinary groups. In the homotopy
fibre, two identifications of the trivial bundle are equivalent
exactly when they differ by a constant gauge transformation. Hence
\[
\pi_0\mathsf{Conn}_{\mathrm{flat}}(g)
\cong C^\infty(\mathbb{R},U(1))/U(1).
\]
For example, $x\mapsto 1$ and $x\mapsto e^{ix}$ give different
components above the same element of $S_g$. Thus $r$ and $q$ both
fail to be injective in this example, even though $c$ is an
equivalence of spaces.
\end{exam}

As the concluding part we will examine a space of coherent lifts in a case of well explored principal bundle.

\subsection{Coherent lifts for a flat circle gerbe}
Let us consider \(U(1)=\mathbb R/\mathbb Z\), with \(t\mapsto e^{2\pi i t}\) and
write \(U_{\mathrm{lc}}\) and \(U_{\mathrm{sm}}\) for the sheaves of
locally constant and smooth $U(1)$-valued functions, respectively, and
\(\Omega^k_{\mathrm{cl}}\) for the sheaf of closed real \(k\)-forms.
For the differential geometry of gerbes, see
\cite[Ch.~V, \S\S\,2--3]{Brylinski1993LoopSpaces}.
The classification of bundle gerbes with connection and the exact sequences
for their flat and topologically trivial classes are recalled in
\cite[Theorem~2.52 and Proposition~2.54]{Bunk2021Gerbes}.
We apply the flat coefficient construction of \cite{Schreiber2013Cohesive}
to compute the truncation map of the Atiyah triangle for circle gerbes.

\begin{prop}\label{circle-gerbe-coherent-lifts}
	Let \(g\colon M\to\mathbf B^2U_{\mathrm{sm}}\) classify a circle gerbe
	on a non-empty paracompact smooth manifold. Choose a flat refinement
	\(F_0=(\nabla_0,\varepsilon_0)\), including an identification of its
	underlying gerbe with \(g\). Then we claim that \(\mathcal L_g\) is equivalent to the
	nerve of the groupoid whose objects are closed \(2\)-forms \(B\) on \(M\)
	and whose arrows are
	\[
	B \xrightarrow{\ a\ } B'
	\quad\Longleftrightarrow\quad
	a\in\Omega^1(M),\qquad B'=B+\mathrm{d}a .
	\]
	Composition is addition of \(1\)-forms, and \(F_0\) corresponds to the
	zero form. Consequently, \(\pi_0\mathcal L_g\) is a torsor for
	\(H^2_{\mathrm{dR}}(M)\). At each lift \(F\),
	\(\pi_1(\mathcal L_g,F)\cong\Omega^1_{\mathrm{cl}}(M)\) as an additive
	group, and \(\pi_k(\mathcal L_g,F)=0\) for \(k\geq2\).
\end{prop}

\begin{proof}
	In smooth stacks the counit \(\flat\mathbf B^2U_{\mathrm{sm}}\to
	\mathbf B^2U_{\mathrm{sm}}\) identifies with
	\(\mathbf B^2U_{\mathrm{lc}}\to\mathbf B^2U_{\mathrm{sm}}\)
	\cite[\S\,2.8]{FiorenzaRogersSchreiber2016Prequantization}.
	This is because evaluation of \(\mathbf B^2U_{\mathrm{sm}}\) at the point gives
	\(K(U(1),2)\) with \(U(1)\) taken as an ordinary group, and the constant
	stack functor preserves deloopings. The normalised logarithmic derivative
	gives an exact sequence of abelian sheaves
	\[
	0\longrightarrow U_{\mathrm{lc}}\longrightarrow U_{\mathrm{sm}}
	\xrightarrow{\ (2\pi i)^{-1}\mathrm{d}\log\ }\Omega^1_{\mathrm{cl}}
	\longrightarrow 0 .
	\]
	Exactness on the right follows by exponentiating local real primitives.
	Delooping gives \(\mathbf B\Omega^1_{\mathrm{cl}}\) as the homotopy fibre
	of \(\mathbf B^2U_{\mathrm{lc}}\to\mathbf B^2U_{\mathrm{sm}}\) over zero.
	Mapping out of \(M\) preserves this fibre. By
	Theorem~\ref{coherent-flat-comparison}, tensoring with \(F_0\) therefore
	gives an equivalence
	\(\mathsf{Map}_{\mathbf H}(M,\mathbf B\Omega^1_{\mathrm{cl}})
	\simeq\mathcal L_g\).

	To describe this mapping space, associate to \(B\) the
	\(\Omega^1_{\mathrm{cl}}\)-torsor of its local primitives. Its sections
	over \(V\subseteq M\) open are the forms \(\alpha\in\Omega^1(V)\)
	satisfying \(\mathrm{d}\alpha=B|_V\).
	Every such torsor arises in this way. It can be seen from the exact sequence
	\(0\to\Omega^1_{\mathrm{cl}}\to\Omega^1\xrightarrow{\mathrm{d}}
	\Omega^2_{\mathrm{cl}}\to0\) and fineness of \(\Omega^1\) which give a
	surjection \(\Omega^2_{\mathrm{cl}}(M)\to H^1(M;\Omega^1_{\mathrm{cl}})\).
	This connecting map sends \(B\) to the class of its torsor of primitives
	under the identification of \(H^1\) with torsor classes
	\cite{Stacks02FQ}.
	For an equivariant isomorphism \(\phi\) between the torsors of \(B\)
	and \(B'\), the difference \(\phi(\alpha)-\alpha\) is independent of
	the choice of local primitive \(\alpha\) of \(B\). These differences
	therefore glue to a global \(a\) such that
	\(\mathrm{d}a=B'-B\). Conversely, each such \(a\) defines an isomorphism.
	This proves the groupoid description. Its components are closed
	\(2\)-forms modulo exact ones, and its automorphisms are closed
	\(1\)-forms. Changing \(F_0\) translates the origin on components.
\end{proof}

\begin{exam}[The truncation map on \(S^2\)]
	Let us take the trivial gerbe on the oriented \(2\)-sphere with its trivial
	flat refinement. Through \(\Theta_0:T_g\cong S_g\), the map \(q\)
	forgets the specified identification. On components it is induced by
	the coefficient map \(\mathbb R\to\mathbb R/\mathbb Z\). This is true, because
	exponentiation takes the exact sequence
	$$0\to\mathbb R_{\mathrm{lc}}\to C^\infty(-,\mathbb R)
	\xrightarrow{\mathrm{d}}\Omega^1_{\mathrm{cl}}\to0$$ to the logarithmic
	derivative sequence above, inducing the identity on
	\(\Omega^1_{\mathrm{cl}}\). Naturality of the connecting maps identifies
	the class of the torsor of primitives with its image in
	\(H^2(S^2;\mathbb R/\mathbb Z)\) after forgetting the identification.
	Since \(H^3(S^2;\mathbb Z)=0\), every flat gerbe here has trivial
	underlying gerbe. Evaluation on the fundamental class gives
	\[
	q:\ \mathbb R\longrightarrow\mathbb R/\mathbb Z,\qquad
	t\longmapsto t\bmod\mathbb Z,\qquad t=\int_{S^2} B .
	\]
	In multiplicative notation, the image of \(B\) is its surface holonomy
	\(\exp(2\pi i\int_{S^2}B)\). A change of trivialisation shifts the
	normalised integral by the Chern number of a line bundle on \(S^2\)
	\cite[\S\,3.3, equations~(3.22)--(3.23)]{FuchsNikolausSchweigertWaldorf2010}.
	Thus changing the integral by a nonzero integer gives a different
	connected component of \(\mathcal L_g\) over the same truncated lift.
\end{exam}

\paragraph{AI use declaration.}
The author used ChatGPT to assist with language editing, typesetting, and consistency checks of mathematical notation, conventions and terminology. The author has reviewed the resulting text and takes full responsibility for the content of this paper.

\section*{Acknowledgements}
I am particularly grateful to my doctoral supervisor, B. Jurčo, for the original idea of generalising Atiyah’s work, and to U. Schreiber for several valuable insights that have greatly enriched this paper.

\bibliographystyle{unsrt}
\bibliography{bibliography}

\end{document}